\documentclass[12pt]{amsart}
\usepackage{amsfonts}
\usepackage{amsfonts,latexsym,rawfonts,amsmath,amssymb,amsthm}
\usepackage[plainpages=false]{hyperref}

\usepackage{graphicx}
\usepackage{amsmath}
\allowdisplaybreaks[4]
\RequirePackage{color}

\numberwithin{equation}{section}

\newcommand{\beq}{\begin{equation}}
\newcommand{\eeq}{\end{equation}}
\newcommand{\beqs}{\begin{eqnarray*}}
\newcommand{\eeqs}{\end{eqnarray*}}
\newcommand{\beqn}{\begin{eqnarray}}
\newcommand{\eeqn}{\end{eqnarray}}
\newcommand{\beqa}{\begin{array}}
\newcommand{\eeqa}{\end{array}}

\newtheorem{Proposition}{Proposition}[section]
\newtheorem{Theorem}[Proposition]{Theorem}
\newtheorem{Lemma}[Proposition]{Lemma}

\newtheorem{Corollary}[Proposition]{Corollary}

\newtheorem{definition}{Definition}

\newtheorem{remark}{Remark}

\title  {Devaney Chaos for Finite-Dimensional Linear Systems in Weak Topology}

\begin{document}



\email{zenghongbo@csust.edu.cn;
qgyang@scut.edu.cn. }


\bibliographystyle{plain}

\maketitle

\baselineskip=15.8pt
\parskip=3pt

\centerline {\bf   Hongbo Zeng}
\centerline {School of Mathematics and Statistics, Changsha University of Science and Technology, China}
\vskip 0.5cm

\centerline {\bf Qigui Yang  }
\centerline {School of Mathematics, South China University of Technology,  China}

\vskip20pt

\noindent {\bf Abstract}:

It is well known that a finite-dimensional linear dynamical system cannot be chaotic with respect to the standard norm topology. This paper shows that a linear map on $\mathbb{R}^n$ can exhibit Devaney chaos when the space is endowed with a weak topology induced by a linear functional. We establish some necessary and sufficient conditions for Devaney chaos in any finite-dimensional real linear dynamical systems under the weak topology. By considering different types of real Jordan canonical forms, we completely characterize the equivalent conditions for strong and weak transitivity, strong and weak density of periodic points, and strong and weak sensitivity in the weak topology, respectively. The results reveal how the algebraic structure and spectral properties of the matrix determine these dynamical properties. Furthermore, we obtain that both the strong and weak versions of the Banks-type  theorem hold in weak topology. In particular, transitivity alone is sufficient to imply the corresponding form of sensitivity, whereas it fails under standard norm topology. Finally, we investigate the relationship between weak Devaney chaos and weak Li–Yorke chaos in weak topology and construct two counterexamples demonstrating that neither notion necessarily implies the other.  These results reveal significant
differences between the dynamical properties
induced by single-functional seminorms and
those arising from the standard norm topology.


 \vskip20pt

\vskip20pt

\baselineskip=15.8pt
\parskip=3pt

\newpage

\maketitle

\baselineskip=15.8pt
\parskip=3.0pt

\section{Introduction}

The study of chaotic behavior is a central theme in the theory of dynamical systems. Chaotic phenomena arise in a wide range of fields relating to dynamical processes including the natural and social sciences. Li and Yorke \cite{a1} first introduced the notion of chaos in 1975. Since then, various notions of chaos have been proposed from different perspectives. In 1986, Devaney \cite{a3}
proposed the widely accepted definition of chaos (topological transitivity, dense periodic
points and sensitivity). Later, in 1992, Banks et al found that topological transitivity together with the density of periodic points implies sensitivity if the dynamical system has no isolated points \cite{q09}. This result is commonly referred to as Banks' theorem. Sensitive dependence on initial conditions (briefly, sensitivity), first defined in \cite{q9}, is one of the most remarkable components of dynamical systems theory, which characterizes the unpredictability in chaotic phenomena and is an integral part of different types of chaos. Besides, topological transitivity (shortly,
transitivity) has been an eternal topic in the study of topological dynamical systems,
which is another crucial measure of system complexity. We can see more instances in \cite{q91,q92}.

Chaos has received considerable attention in recent years. Chaos occurs in both finite- and infinite-dimensional nonlinear systems. Please see \cite{q93,q94} for the existence of chaos for the finite-dimensional
nonlinear systems governed by ordinary differential equations, and \cite{q95,q96,q97} for chaotic results
on the infinite-dimensional nonlinear systems governed by partial differential equations.

Linear systems can also exhibit chaos, but they must be considered in the infinite-dimensional spaces. Linear dynamics provides a useful setting in which to examine these notions through the algebraic and spectral properties of operators. In
1991, Godefroy and Shapiro  \cite{q98} first introduced the Devaney chaos in linear systems. Regarding the chaos of linear systems, there are two other generally accepted concepts of
chaos: Li-Yorke chaos \cite{q99} and distributional chaos \cite{q89}. On the one hand, linear chaos is linked to infinite-dimensional spaces. The reason is that a continuous map on a compact metric space is conjugate to the restriction of a linear operator on certain invariant set. More specifically, the same operator can be taken
for all nonlinear systems, and the operator is even chaotic \cite{q88}. On the other hand, the finite-dimensional
linear systems are not chaotic in the setting with the standard norm topology, see for example  \cite{q89,q88}.  This makes it natural to
ask whether changing the topology can lead to different dynamical behavior.

The weak topology is a natural alternative because it is generated by continuous linear functionals and is closely connected with the structure of locally convex spaces. When Banach spaces are endowed with the weak topology, some interesting and important results on
functional analysis are established \cite{q87}. Moreover, in the theory of Hilbert spaces, weak topology plays an
essential role \cite{q86}. However, to the best of our knowledge, relatively little attention has been paid to the complexity of
both finite- and infinite-dimensional linear systems under the weak topology. For the infinite-dimensional
linear systems, Shkarin \cite{q85} showed that there exists a weakly supercyclic unitary operator on a separable
Hilbert space, which is not weakly sequentially supercyclic. Bayart and Matheron \cite{q84} established a Weak
Angle Criterion for the existence of supercyclic vector in weak topology on a separable Banach space.
For the finite-dimensional linear systems, Zhang and Chen \cite{q83} proved the existence of strong (weak) Li-Yorke chaos
in weak topology for linear maps on $\mathbb{R}^2$. Meanwhile, they obtained some sufficient conditions for the Li-Yorke chaos in weak topology.  Subsequent work by Zhu and Yang extended this investigation to $n$-dimensional Euclidean spaces endowed with the weak topology \cite{q82}. Moreover, Zhang et al \cite{q76} subsequently investigated Li-Yorke chaos for flows generated by finite-dimensional linear differential equations under a weak topology. In the Hilbert space setting, Yang and Zhu \cite{q78} studied weak Li-Yorke chaos for linear operators, obtaining criteria in terms of irregular and semi-irregular vectors and treating, among other cases, diagonalizable operators, Jordan blocks, and upper triangular operators. They further considered the initial-boundary value problem for one-dimensional wave equations with linear boundary conditions and established Li-Yorke chaotic behavior under a weak topology \cite{q77}. These works demonstrate that changing from the norm topology to a weak topology can substantially alter the observed dynamics of linear systems and equations.

Motivated by these developments, we introduce and investigate strong and weak versions of transitivity, density of periodic points, sensitivity, and Devaney chaos in weak topology for the finite-dimensional linear
systems in seminorm-based weak-topology framework adopted in
\cite{q82,q83}.  The analysis is organized according to the real Jordan canonical forms of the matrices, including real diagonal blocks, nontrivial real Jordan blocks, diagonal blocks associated with nonreal eigenvalues, nontrivial complex Jordan blocks, and mixed real-complex blocks. For each class, we derive criteria for the dynamical properties under consideration. Some equivalent conditions for strong (weak) transitivity, density of periodic points, sensitivity, and Devaney chaos in weak topology are established. These conditions further
clarify the existence and mechanism of chaos for the linear systems on $\mathbb{R}^n$ with the weak topology. Compared with  Li-Yorke chaos in weak topology for linear maps on $\mathbb{R}^n$ \cite{q83}, in this paper we have completely solved the problem of determining Devaney chaos in weak topology for linear maps in a finite-dimensional space. Finally, we also examine the corresponding strong and weak Banks-type theorem and compare weak Devaney chaos with weak Li-Yorke chaos. In particular, two counterexamples are constructed to demonstrate that weak Devaney chaos does not necessarily imply weak Li-Yorke chaos, which contrasts with the classical result that Devaney chaos implies Li-Yorke chaos under standard topological assumptions, and that weak Li-Yorke chaos does not necessarily imply weak Devaney chaos. These examples reveal a fundamental difference between the relationships of these two notions of chaos in the weak-topology setting and their classical counterparts.

The paper is organized as follows. Section 2 collects the linear-algebraic and functional-analytic preliminaries and introduces the dynamical notions used throughout the paper. The main conclusions will be given in the last four sections.   Section 3 focuses on the investigation of transitivity in weak topology in finite-dimensional Euclidean spaces. The density of periodic points in weak topology in finite-dimensional Euclidean spaces are considered in Section 4.  Section 5 establishes sensitivity criteria. And Section 6 combines these results to characterize Devaney chaos in weak topology and discusses the Banks-type theorem and the relation with weak Li-Yorke chaos.

\section{Preparations and basic Lemmas}

This section gathers the linear-algebraic and functional-analytic facts needed in the subsequent classification. We also state the dynamical definitions in a form adapted to the seminorms generated by continuous linear functionals; related background can be found in \cite{q83}. 

Throughout this paper, let
$\mathbb N=\{1,2,3,\ldots\}$, $\mathbb{R}^n$ be $n$-dimensional Euclidean
space, where $n\in \mathbb N$, $A$ be an $n\times n$  real matrix, the linear operator $T:\mathbb{R}^n\to \mathbb{R}^n$ be $Tx=Ax$ with $x\in \mathbb{R}^n$, and
$e_i=(0,\ldots,0,\underset{i\text{-th}}{1},
0,\ldots,0)^T (i=1,\ldots,n)$
denote the $i$-th standard basis vector of $\mathbb R^n$, unless otherwise stated.
We also denote by $I_n$ the $n\times n$ identity matrix
and by $\operatorname{diag}(A_1,\ldots,A_m)$
the block diagonal matrix with diagonal blocks
$A_1,\ldots,A_m$.

\subsection{Linear algebra}
In this subsection, we go over certain basic concepts and lemmas of linear algebra, which are sourced from \cite{q81,q93}.

 Recall that for an $n\times n$ real matrix $A$, its eigenvalues are the solutions to the equation $|\lambda I_n-A|=0$.

\begin{definition}
	The matrices $A$ and $B$ are said to be similar if there exists a nonsingular matrix $S$ such that $A=SBS^{-1}$.
	\end{definition}
\begin{Lemma}(\cite{q93})
 Suppose that an $n\times n$ matrix $A$ has distinct eigenvalues. Then there exists a nonsingular matrix $S$ such that
 	\[
 	S^{-1}AS=\begin{pmatrix} \mu_1 & & & & & \\ & \ddots & & & & \\ & & \mu_m & & & \\ & & & D(\lambda_1) & & \\ & & &  & \ddots & \\ & & & & & D(\lambda_r) \end{pmatrix},
 	\]
where $D(\lambda_j)$ $(1\le j\le r)$
is a $2\times2$ real matrix associated with
the conjugate eigenvalue pair
$\lambda_j=a_j+ib_j$ and
$\overline{\lambda_j}=a_j-ib_j$, and
\[
D(\lambda_j)=
\begin{pmatrix}
a_j&-b_j\\
b_j&a_j
\end{pmatrix}.
\]

\end{Lemma}

\begin{Lemma}\cite{q93}
		Let $A$ be an $n\times n$ real matrix with repeated eigenvalues. Then there exists a nonsingular matrix $S$ such that
\[
 	S^{-1}AS=\begin{pmatrix} B_1 & & \\ & \ddots & \\ & & B_m\end{pmatrix},
 	\]
where $B_j$ $(1\le j\le m)$ is a square matrix of one of the following forms
$$
\begin{pmatrix} \lambda & 1 & & &\\ & \lambda & 1 & & \\ & & \ddots & \ddots & & \\ & & & \lambda & 1\\ & & & & \lambda\end{pmatrix} \text{ and } \begin{pmatrix} D & I_2 & & &\\ & D & I_2 & & \\ & & \ddots & \ddots & & \\ & & & D & I_2\\ & & & &D\end{pmatrix},
$$
where 
\[
D=\begin{pmatrix}a&-b\\b&a\end{pmatrix},
\]
in which $a,b,\lambda\in  \mathbb{R}$ with $b\neq 0$. The special cases when
\[
B_j=\begin{pmatrix}a&-b\\b&a\end{pmatrix} \text{ or } B_j=\begin{pmatrix} \lambda & & \\ & \ddots & \\ & & \lambda\end{pmatrix}
\]
are allowed.

\end{Lemma}

\begin{Lemma}\cite{q81}
		Let $A$ be a $2\times2$ real matrix with conjugate complex eigenvalues. Then there exists a real invertible matrix $S$ such that $A = SBS^{-1}$, where 
		\[
		B=\begin{pmatrix}
			a & b \\
			-b & a
		\end{pmatrix}
		.
		\]
		Besides, $B$ can be expressed as
\[\begin{pmatrix}
		cos(2\pi\theta) & -sin(2\pi\theta) \\
		sin(2\pi\theta) & cos(2\pi\theta)
	\end{pmatrix}
	\begin{pmatrix}
		r & 0 \\
		0 & r
	\end{pmatrix}
	\]
where $r=\sqrt{a^2+b^2}>0$ and $\theta\in(0,\frac{1}{2})\cup (\frac{1}{2},1)$ is the counterclockwise angle from the positive $x$-axis to the vector $(a,b)^T$. 

	\end{Lemma}

For the convenience of the following proof, in this paper, we will consider the following five forms of $n\times n$ real matrix $A$:

(i)  Real diagonal matrices

\begin{equation}\label{21}
A=\operatorname{diag}\big(
 \lambda_1,\ldots, \lambda_n\big)=\begin{pmatrix} \lambda_1 & & \\ & \ddots & \\ & & \lambda_n \end{pmatrix},
\end{equation}
where all $\lambda_1,\lambda_2,...,\lambda_n$ are real numbers.

(ii)  Nontrivial real Jordan blocks

\begin{equation}\label{22}
A=\operatorname{diag}\big(
J_{m_1}(\lambda_1),\ldots,J_{m_r}(\lambda_r)
\big)=\begin{pmatrix} J_{m_1}(\lambda_1) & & \\ & \ddots & \\ & & J_{m_r}(\lambda_r) \end{pmatrix},
\end{equation}
where $$
J_{m_i}(\lambda_i)=\begin{pmatrix} \lambda_i & 1 & & &\\ & \lambda_i & 1 & & \\ & & \ddots & \ddots & & \\ & & & \lambda_i & 1\\ & & & & \lambda_i \end{pmatrix}_{m_i\times m_i},$$ $\sum_{i=1}^rm_i=n$, $m_i\ge1$, there is $j\in\{1,2,...,r\}$ such that $m_j\ge2$, all $\lambda_1,\lambda_2,...,\lambda_r$ are real numbers, and $m_i$ denotes the order of Jordan block $J_{m_i}$.

(iii) Real block-diagonal matrix with nonreal eigenvalues

\begin{equation}\label{23}
A=\operatorname{diag}\big(
D(\lambda_1),\ldots,D(\lambda_{n/2})
\big)=\begin{pmatrix} D(\lambda_1) & & \\ & \ddots & \\ & & D(\lambda_{\frac{n}{2}}) \end{pmatrix},
\end{equation}
where $D(\lambda_j)=\begin{pmatrix}a_j&-b_j\\b_j&a_j\end{pmatrix}=\begin{pmatrix}cos2\pi\theta_j&-sin2\pi\theta_j\\
sin2\pi\theta_j&cos2\pi\theta_j \end{pmatrix}\begin{pmatrix}r_j&0\\
0&r_j\end{pmatrix}$, $\lambda_j=a_j+ib_j=r_je^{2\pi i\theta_j}\in\mathbb C$ with $b_j\ne0$,  $r_j=\sqrt{a_j^2+b_j^2}>0$, $\theta_j\in(0,\frac{1}{2})\cup (\frac{1}{2},1)$, $j\in \{1,...,\frac{n}{2}\}$, the eigenvalues of $D(\lambda_j)$ over $\mathbb C$
are $\lambda_j$ and $\overline{\lambda_j}$.

(iv) Nontrivial complex Jordan blocks

\begin{equation}\label{24}
A=\operatorname{diag}\big(
\mathcal J_{m_1}(\lambda_1),\ldots,
\mathcal J_{m_t}(\lambda_t)
\big)=\begin{pmatrix} \mathcal J_{m_1}(\lambda_1) & & \\ & \ddots & \\ & & \mathcal J_{m_t}(\lambda_t) \end{pmatrix},
\end{equation}
where $$
\mathcal J_{m_i}(\lambda_i)=\begin{pmatrix} D(\lambda_i) & I_2 & & &0\\ & D(\lambda_i) & I_2 & & \\ & & \ddots & \ddots & & \\ & & & D(\lambda_i) & I_2\\ 0& & & & D(\lambda_i) \end{pmatrix}_{2m_i\times 2m_i},$$
$2\sum_{j=1}^tm_j=n$, $m_j\ge1$ and there is $l\in\{1,2,...,t\}$ such that $m_l\ge2$.

(v) Mixed matrices containing both real and nonreal complex eigenvalues

\begin{equation}\label{25}
\begin{aligned}
A&=\operatorname{diag}\big(
J_{q_1}(\mu_1),\ldots,J_{q_s}(\mu_s),\mathcal J_{m_1}(\lambda_1),\ldots,
\mathcal J_{m_t}(\lambda_t)
\big)\\
&=\begin{pmatrix} J_{q_1}(\mu_1) & & & & & \\ & \ddots & & & & \\ & & J_{q_s}(\mu_s) & & & \\ & & & \mathcal J_{m_1}(\lambda_1) & & \\ & & &  & \ddots & \\ & & & & & \mathcal J_{m_t}(\lambda_t) \end{pmatrix},
\end{aligned}
\end{equation}
where $\sum_{i=1}^sq_i+2\sum_{j=1}^tm_j=n$, $q_i,m_j\ge1$, $\mu_i\in\mathbb R$, and
$\lambda_j=a_j+ib_j\in\mathbb C$ with $b_j\ne0$.
\begin{remark}
The five classes above form a mutually exclusive
and exhaustive classification of real Jordan
canonical forms. Indeed, every real square matrix is similar
over $\mathbb R$ to a real Jordan canonical form.
According to whether its spectrum is real, nonreal,
or mixed, and whether its corresponding Jordan blocks
are trivial or nontrivial, it belongs to exactly one
of the five classes above.
\end{remark}

\subsection{Functional analysis}
In the present subsection, a review is conducted on certain fundamental concepts originating from functional analysis, as documented in  \cite{q87,q83}.
	
Let $\mathbb{F}$ denote either the real field $\mathbb{R}$ or the complex  field $\mathbb{C}$. For simplicity, consider only the case $\mathbb{F}=\mathbb{R}$ in this paper.
	
	\begin{definition}
		Let $\mathcal{X}$ be a vector space over $\mathbb{F}=\mathbb{R}$. An inner product on $\mathcal{X}$ is a function $\langle\cdot,\cdot\rangle:\mathcal{X}\times\mathcal{X}\to\mathbb{F}$ such that, for any $\alpha,\beta\in\mathbb{F}$ and $x,y,z$ in $\mathcal{X}$, the following hold:

\begin{enumerate}
			\item $\langle\alpha x+\beta y,z\rangle=\alpha\langle x,z\rangle+\beta\langle y,z\rangle$,
			\item $\langle x,\alpha y+\beta z\rangle=\alpha\langle x,y\rangle+\beta\langle x,z\rangle$,
			\item $\langle x,x\rangle\geq0$,
			\item $\langle x,y\rangle=\langle y,x\rangle$,
			\item $\langle x,x\rangle = 0$ $\Rightarrow$ $x = 0$.
		\end{enumerate}
	\end{definition}
	
	\begin{definition}
		A Hilbert space is a vector space $\mathcal{H}$ over $\mathbb{F}$ together with an inner product $\langle\cdot,\cdot\rangle$ such that relative to the metric $d(x,y)=\langle x - y,x - y\rangle^{1/2}=\|x - y\|$ induced by the norm, $\mathcal{H}$ is a complete metric space.
	\end{definition}
	
	\begin{Lemma}
		(Riesz Representation Theorem) Let $\mathcal{H}$ be a Hilbert space. For a bounded linear functional $L:\mathcal{H}\to\mathbb{F}$, there is a unique vector $h_0$ in $\mathcal{H}$ such that $L(h)=\langle h,h_0\rangle$ for all $h\in\mathcal{H}$.
	\end{Lemma}
\begin{definition}
		A topological vector space is a vector space $\mathcal{X}$ together with a topology such that, with respect to this topology:
		\begin{enumerate}
			\item The map of $\mathcal{X}\times\mathcal{X}\to\mathcal{X}$ defined by $(x,y)\to x + y$ is continuous;
			\item The map of $\mathbb{F}\times\mathcal{X}\to\mathcal{X}$ defined by $(\alpha,x)\to\alpha x$ is continuous,
		\end{enumerate}
		where $\overline{\alpha}=\alpha$ by $\mathbb{F}=\mathbb{R}$ in this paper.
\end{definition}

\begin{definition}
		Let $\mathcal{X}$  be a vector space over $\mathbb{F}$. A seminorm is a function $p: \mathcal{X}\to [0,\infty)$ with the following properties:
\begin{enumerate}
			\item  $p(x+y)\le p(x)+p(y)$ for all $x,y\in\mathcal{X}$,
			\item $p(\alpha x)=|\alpha| p(x)$ for all $\alpha\in \mathbb{F}$ and $x\in\mathcal{X}$.\\
A norm, denoted by $\|\cdot\|$,  is a seminorm $p$ such that 
\item $x$=0 if $p(x)=0$.
		\end{enumerate}

\end{definition}

\begin{definition}
		A normed space is defined as a pair $(\mathcal{X},\|\cdot\|)$, where $\mathcal{X}$ represents a vector space and $\|\cdot\|$ is a norm defined on $\mathcal{X}$. A Banach space is a normed space that is complete with respect to the metric induced by the norm.
	\end{definition}
	
	\begin{definition}
		A locally convex space is a topological vector space. Its topology is determined by a family of seminorms $\mathcal{P}$ such that $\bigcap_{p\in\mathcal{P}}\{x : p(x)=0\}=\{0\}$.
	\end{definition}

	\begin{remark}
		Let $\mathcal{X}$ be a normed space and $\mathcal{X}^*$ denote the set of all bounded linear functionals on $\mathcal{X}$. For every $x^*\in\mathcal{X}^*$, define $p_{x^*}(x)=|x^*(x)|$. Then, $p_{x^*}$ is a seminorm. Moreover, if $\mathcal{P}=\{p_{x^*}:x^*\in\mathcal{X}^*\}$, then $\mathcal{P}$ endows $\mathcal{X}$ with the structure of a locally convex space. The topology on $\mathcal{X}$ defined by these seminorms is known as the standard weak topology. Throughout this paper, we investigate the
dynamical properties associated with
single-functional seminorms, following
the framework adopted in \cite{q82,q83}.
In particular, the terms strong and weak
refer to universal and existential
quantification, respectively, over the
nonzero continuous linear functionals.
They should not be interpreted as referring
to the standard weak topology itself. 
		
		For a locally convex space $\mathcal{X}$, let $\mathcal{X}^*$ be the space of continuous (bounded) linear functionals on $\mathcal{X}$. For any $x^*,y^*\in\mathcal{X}^*,x\in\mathcal{X}$ and $\alpha\in\mathbb{F}$, define $(\alpha x^* + y^*)(x)=\alpha x^*(x)+y^*(x)$. This definition induces a natural vector-space structure on $\mathcal{X}^*$. For convenience, we use $\langle x,x^*\rangle$ to denote $x^*(x)$ for $x\in\mathcal{X}$ and $x^*\in\mathcal{X}^*$.
	\end{remark}

\begin{definition}
		Let $\mathcal{X}$ be a locally convex space and $\mathcal{X}^*$ be the space of continuous linear functionals on $\mathcal{X}$. Then, the standard weak topology on $\mathcal{X}$ is specified by the collection of seminorms $\{p_{x^*}:x^*\in\mathcal{X}^*\}$, where $p_{x^*}(x)=\vert\langle x,x^*\rangle\vert$ for $x\in\mathcal{X}$ and $x^*\in\mathcal{X}^*$.  A basic neighborhood of a point $x\in \mathcal{X}$ in the  standard weak topology is given by
$U(x;x_1^*,\ldots,x_m^*;
\varepsilon_1,\ldots,\varepsilon_m)=
\bigcap_{j=1}^{m}
\left\{
y\in X:
|\langle y-x,x_j^*\rangle|<\varepsilon_j
\right\}$,
where $m\in\mathbb N$, $x_j^*\in \mathcal{X}^*$, and
$\varepsilon_j>0$ for $j=1,\ldots,m$.
\end{definition}

\subsection{Transitivity, Sensitivity and Devaney chaos}
Following the seminorm-based framework for weak topology
adopted in \cite{q83,q82}, we introduce the notions of strong and weak transitivity (sensitivity, dense periodic point,  Devaney chaos,  respectively) in weak topology. Recall that for the  topological dynamical systems $(X,d)$ with the metric $d$,  denote by $$U(x,\varepsilon)=\{y\in X:d(y,x)<\varepsilon\}$$ the open neighborhood of a point $x\in X$. Similarly,  we can examine neighborhoods
determined by a single continuous linear functional.
For $x\in \mathcal{X}$, $x^*\in\mathcal{X}^*\setminus\{0\}$, and
$\varepsilon>0$, define the open neighborhood of $x$ in weak topology by
$$U(x,x^*,\varepsilon)=\{y\in \mathcal{X}:p_{x^*}(y-x)<\varepsilon\}=\{y\in \mathcal{X}:
|\langle y-x,x^*\rangle|<\varepsilon\}.$$
The use of these single-functional neighborhoods allows
the dynamical behavior of an operator to be examined
through individual continuous linear functionals.
More precisely, a weak property will mean that there
exists at least one nonzero functional $x^*\in \mathcal{X}^*$
for which the corresponding condition holds, whereas
the associated strong property requires the condition
to hold for every nonzero $x^*\in \mathcal{X}^*$.
This distinction follows the functional-wise viewpoint
of the strong and weak Li-Yorke framework in
\cite{q83,q82} and will be used consistently in the
definitions below. Besides, a neighborhood determined by a single functional
is a special weakly open neighborhood corresponding
to the case $m=1$ in the standard weak topology.

\begin{definition}
Consider a locally convex space  $\mathcal{X}$ and an operator $T: \mathcal{X}\to\mathcal{X}$. $T$ is said to be weakly transitive in weak topology, if there exists a nonzero $x^*\in\mathcal{X}^*$ such that for any $x,y\in \mathcal{X}$ and $\varepsilon>0$, there exists an $m\in \mathbb{N}$ such that $T^m(p_{x^*}(x,\varepsilon))\cap p_{x^*}(y,\varepsilon)\neq\emptyset$, where $p_{x^*}(x,\varepsilon)=U(x,x^*,\varepsilon)=\{z\in \mathcal{X}: p_{x^*}(x-z)<\varepsilon\}$. Equivalently, if for any $x,y\in \mathcal{X}$ and $\varepsilon>0$, there exist $m\in \mathbb{N}$ and $z\in \mathcal{X}$ such that $|\langle z-x,x^*\rangle|<\varepsilon$ and $|\langle T^m(z)-y,x^*\rangle|<\varepsilon$. $T$  is said to be strongly transitive in weak topology, if for any nonzero $x^*\in\mathcal{X}^*$, for any $x,y\in \mathcal{X}$ and for any $\varepsilon>0$, there exists an $m\in \mathbb{N}$ such that $T^m(p_{x^*}(x,\varepsilon))\cap p_{x^*}(y,\varepsilon)\neq\emptyset$.

\end{definition}

\begin{definition}
Consider a locally convex space  $\mathcal{X}$ and an operator $T: \mathcal{X}\to\mathcal{X}$. A point $x\in \mathcal{X}$ is called $k$-periodic if there exists a $k\in \mathbb{N}$ such that $T^{k}(x)=x$. If the period is 1, it is a fixed point. The operator $T$  is said to have weakly dense periodic points in weak topology, if there exists a nonzero $x^*\in\mathcal{X}^*$ such that for any $x\in \mathcal{X}$ and $\varepsilon>0$, there exists a periodic point $y\in \mathcal{X}$ such that $p_{x^*}(x-y)<\varepsilon$. The operator $T$  is said to have strongly dense periodic points in weak topology, if for any nonzero $x^*\in\mathcal{X}^*$, for any $x\in \mathcal{X}$ and for any $\varepsilon>0$, there exists a periodic point $y\in \mathcal{X}$ such that $p_{x^*}(x-y)<\varepsilon$.

\end{definition}

\begin{definition}
	Consider a locally convex space  $\mathcal{X}$ and an operator $T: \mathcal{X}\to\mathcal{X}$.  $T$ is called weakly sensitive in weak topology if there is a $\delta>0$ and a nonzero $x^*\in\mathcal{X}^*$ such that for any $x\in \mathcal{X}$ and any $\varepsilon>0$, there exist $x_0,y_0\in\mathcal{X}$ and $m\in\mathbb{N}$ with $p_{x^*}(x_0-x)<\varepsilon$ and $p_{x^*}(y_0-x)<\varepsilon$ satisfying $p_{x^{*}}(T^{m}x_0-T^{m}y_0)>\delta$. $T$ is called strongly sensitive in weak topology if there is a $\delta>0$  such that for any nonzero $x^*\in\mathcal{X}^*$, any $x\in \mathcal{X}$ and any $\varepsilon>0$, there exist $x_0,y_0\in\mathcal{X}$ and $m\in\mathbb{N}$ with $p_{x^*}(x_0-x)<\varepsilon$ and $p_{x^*}(y_0-x)<\varepsilon$ satisfying $p_{x^{*}}(T^{m}x_0-T^{m}y_0)>\delta$. 
	\end{definition}

\begin{definition}
Consider a locally convex space  $\mathcal{X}$ and an operator $T: \mathcal{X}\to\mathcal{X}$. $T$  is said to be weakly Devaney chaotic in weak topology if it is weakly transitive in weak topology, has weakly dense periodic points in weak topology, and is  weakly sensitive in weak topology.  $T$  is said to be strongly Devaney chaotic in weak topology if it is strongly transitive in weak topology, has strongly dense periodic points in weak topology, and is strongly sensitive in weak topology.
\end{definition}

For comparison with the Devaney chaos, we also recall the weak and
strong Li-Yorke chaos in weak topology notions used in the cited literature.
\begin{definition}(\cite{q83})
		Consider a locally convex space  $\mathcal{X}$ and an operator $T: \mathcal{X}\to\mathcal{X}$. $T$ is said to be weakly Li-Yorke chaotic in weak topology if there are a uncountable set $S$ of $\mathcal{X}$ and a nonzero $x^*\in\mathcal{X}^*$ such that for any $x,y\in S$ satisfying
		\[
		\liminf_{k \to \infty} p_{x^*}(T^k x - T^k y) = 0 \quad \text{and} \quad \limsup_{k \to \infty} p_{x^*}(T^k x - T^k y) > 0.
		\]
$T$ is said to be strongly Li-Yorke chaotic in weak topology if  there is a uncountable set $S$ of $\mathcal{X}$ such that for any $x,y\in S$ and for any nonzero $x^*\in\mathcal{X}^*$ satisfying
		\[
		\liminf_{k \to \infty} p_{x^*}(T^k x - T^k y) = 0 \quad \text{and} \quad \limsup_{k \to \infty} p_{x^*}(T^k x - T^k y) > 0.
		\]

	\end{definition}	

\begin{remark}
It is easy to see that if operators $T_1$ and $T_2$ are topologically conjugate, then $T_1$ is Devaney chaotic in weak topology
if and only if $T_2$ is Devaney chaotic in 
weak topology. Besides, if $n\times n$ real matrices $A$ and $B$ are similar, then $T|_A$ and $T|_B$ are topologically conjugate, where $T|_A$ and
$T|_B$ be the linear dynamical systems induced by
$A$ and $B$, respectively. Therefore, by the real Jordan canonical form theorem, the study of Devaney chaos for arbitrary finite-dimensional real matrices can be reduced to that for their real Jordan canonical forms. Indeed, every real matrix is similar to a real Jordan canonical form, and the corresponding linear dynamical systems are conjugate. Therefore, in the following sections, we only need to investigate five classes of real matrices given above. This classification provides a systematic framework for establishing the dynamical properties of general finite-dimensional linear systems.

\end{remark}

\section{Transitivity  in weak topology}
  This section focuses on the investigation of transitivity in weak topology in $n$-dimensional Euclidean spaces. We characterize weak and strong
transitivity in weak topology for the five classes of real matrices
introduced in Section 2. The results are established
by explicit matrix computations and constructions
based on the definitions of transitivity.

\begin{Theorem}\label{th2}
Let $A$ be the real diagonal matrix defined in
\eqref{21}, and let $T(x)=Ax$ on $\mathbb R^n$. Then the following statements hold:

(i) If there exist $i,j\in \{1,2,...,n\}$ such that $\lambda_i\neq \lambda_j$, then linear operator  $T$ is weakly transitive in weak topology.

(ii) If $\lambda_1=\lambda_2=...=\lambda_n$, then linear operator  $T$ is not weakly transitive in weak topology.

(iii) The linear operator  $T$ is never strongly transitive  in weak topology, regardless of the values of
$\lambda_1,\ldots,\lambda_n$.
\end{Theorem}

\begin{proof}
(i) Since there exist $i,j\in \{1,2,...,n\}$ such that $\lambda_i\neq \lambda_j$. Without loss of generality, assume that $i<j$, then we can choose $x_a^*=e_i+e_j\in\mathbb{R}^{n*}\backslash\{0\} $. For any $x=(x_1,...,\underset{i\text{-th}}{x_i},...,\underset{j\text{-th}}{x_j},...,x_n)^T$, $y=(y_1,...,\underset{i\text{-th}}{y_i},...,\underset{j\text{-th}}{y_j},...,y_n)^T\in \mathbb{R}^n$ and $\varepsilon>0$, take
$$x_a=x+\left(
\frac{\lambda_jx_i-y_i+\lambda_jx_j-y_j}
{\lambda_j-\lambda_i}-x_i
\right)e_i+\left(
\frac{y_i-\lambda_ix_i+y_j-\lambda_ix_j}
{\lambda_j-\lambda_i}-x_j
\right)e_j\in \mathbb{R}^n.$$
By direct computation, one has

$$\left|\langle x_a-x,x_a^*\rangle\right|=\left|\frac{\lambda_jx_i-y_i+\lambda_jx_j-y_j}{\lambda_j-\lambda_i}-x_i+\frac{y_i-\lambda_ix_i+y_j-\lambda_ix_j}{\lambda_j-\lambda_i}-x_j \right|=0<\varepsilon$$
and
\begin{equation*}
\begin{aligned}
\left|\langle T(x_a)-y,x_a^*\rangle\right|=&\left|\langle A(x_a)-y,x_a^*\rangle\right|\\
=&\left|\lambda_i\times \frac{\lambda_jx_i-y_i+\lambda_jx_j-y_j}{\lambda_j-\lambda_i}-y_i+\lambda_j\times\frac{y_i-\lambda_ix_i+y_j-\lambda_ix_j}{\lambda_j-\lambda_i}-y_j \right|\\
=&0<\varepsilon.
\end{aligned}
\end{equation*}
Therefore, take $m=1$, we have $T^m(p_{x_a^*}(x,\varepsilon))\cap p_{x_a^*}(y,\varepsilon)\neq\emptyset$, and thus $T$ is weakly transitive in weak topology.

(ii) If $\lambda_1=\lambda_2=...=\lambda_n$ and $\left|\lambda_1\right|>1$, then for any nonzero $x^*=(x_1^*,...,x_i^*,...,x_n^*)^T\in\mathbb{R}^{n*}$, take
$$x_b=\frac{4}{|x^*|}x^*\in \mathbb{R}^n \text{ and } y_b=\frac{2}{|x^*|}x^*\in \mathbb{R}^n.$$
Let $\varepsilon_a=|x^*|>0$. It is easy to see that $T^m(p_{x^*}(x_b,\varepsilon_a))\cap p_{x^*}(y_b,\varepsilon_a)=\emptyset$ for any $m\in \mathbb{N}$. In fact, if there is an $m\in \mathbb{N}$ such that 
$T^m(p_{x^*}(x_b,\varepsilon_a))\cap p_{x^*}(y_b,\varepsilon_a)\neq\emptyset$. That is to say, there are an $m\in \mathbb{N}$ and a $z
\in \mathbb{R}^n$ such that 
\begin{equation*}
p_{x^*}(z-x_b)<\varepsilon_a \text{ and } p_{x^*}(T^mz-y_b)<\varepsilon_a, 
\end{equation*}
which imply that
\begin{equation*}
p_{x^*}(z-x_b)<|x^*| \text{ and } p_{x^*}(T^mz-y_b)<|x^*|. 
\end{equation*}
Further, we have
\begin{equation}\label{ch01}
3|x^*|<p_{x^*}(z)< 5|x^*| \text{ and } |x^*|<|\lambda_1|^mp_{x^*}(z)< 3|x^*|.
\end{equation}
Since $|\lambda_1|>1$, $(\ref{ch01})$ is impossible.
Therefore, $T$ is not weakly transitive in weak topology.

If $\lambda_1=\lambda_2=...=\lambda_n$ and $\left|\lambda_1\right|\le 1$, then for any nonzero $x^*=(x_1^*,...,x_i^*,...,x_n^*)^T\in\mathbb{R}^{n*}$, take
$$y_c=\frac{4}{|x^*|}x^*\in \mathbb{R}^n \text{ and } x_c=\frac{2}{|x^*|}x^*\in \mathbb{R}^n.$$
Let $\varepsilon_a=|x^*|>0$. With the similar argument, one can get that $T^m(p_{x^*}(x_c,\varepsilon_a))\cap p_{x^*}(y_c,\varepsilon_a)=\emptyset$ for any $m\in \mathbb{N}$. Therefore, $T$ is not weakly transitive in weak topology.


(iii) Take $x_b^*=e_1\in\mathbb{R}^{n*}\backslash\{0\}$. If $|\lambda_1|>1$, then take $x_d=4e_1,y_d=2e_1\in \mathbb{R}^n$ and $\varepsilon_b=1$. Similarly, it is easy to see that $T^m(p_{x_b^*}(x_d,\varepsilon_b))\cap p_{x_b^*}(y_d,\varepsilon_b)=\emptyset$ for any $m\in \mathbb{N}$. Therefore, $T$ is not strongly transitive in weak topology.

If $0\leq|\lambda_1|\leq1$, then take $x_e=2e_1,y_d=4e_1\in  \mathbb{R}^n$ and $\varepsilon_b=1$. Again, it is clear that $T^m(p_{x_b^*}(x_e,\varepsilon_b))\cap p_{x_b^*}(y_e,\varepsilon_b)=\emptyset$ for any $m\in \mathbb{N}$. Therefore, $T$ is not strongly transitive  in weak topology.

\end{proof}

\begin{Theorem}\label{th3}
Let $A$ be the real Jordan matrix defined in
\eqref{22}, where at least one Jordan block
is nontrivial, and let $T(x)=Ax$ on $\mathbb R^n$. Then the following statements hold:


(i) The linear operator  $T$ is weakly transitive in weak topology for every choice
of the real eigenvalues
$\lambda_1,\ldots,\lambda_r$.

(ii) The linear operator  $T$ is not strongly transitive in weak topology, regardless of the values of
$\lambda_1,\ldots,\lambda_r$.
\end{Theorem}

\begin{proof}
(i) Since $A$ is the real Jordan matrix defined in
\eqref{22}, there is a $j\in\{1,2,...,r\}$ such that $m_j\ge2$, that is,
$$
J_{m_j}(\lambda_j)=\begin{pmatrix} \lambda_j & 1 & & &\\ & \lambda_j & 1 & & \\ & & \ddots & \ddots & & \\ & & & \lambda_j & 1\\ & & & & \lambda_j \end{pmatrix}_{m_j\times m_j}.
$$

 By direct calculation, for any $k\in \mathbb{N}$, we have 
\begin{equation}\label{kci}
J_{m_j}^k(\lambda_j)=\begin{pmatrix} \lambda_j^k & C_k^1\lambda_j^{k-1} & C_k^2\lambda_j^{k-2} & \ddots & C_k^{m_j-1}\lambda_j^{k-m_j+1}\\ &  \lambda_j^k & C_k^1\lambda_j^{k-1} & \ddots & C_k^{m_j-2}\lambda_j^{k-m_j+2} \\ & & \ddots & \ddots & & \\ & & & \lambda_j^k & C_k^1\lambda_j^{k-1}\\ & & & & \lambda_j^k \end{pmatrix}_{m_j\times m_j},
\end{equation}
where \[C_k^l=\begin{cases}
0, &  \text{if}\quad k<l, \\
\frac{k!}{l!(k-l)!}, &  \text{if}\quad k\ge l.
\end{cases}\]

Denote $q=m_1+...+m_j$.
Take $x_a^*=e_{q-1}+e_{q}\in\mathbb{R}^{n*}\backslash\{0\}$. For any $x=(x_1,...,x_n)^T,y=(y_1,...,y_n)^T\in \mathbb{R}^n$ and $\varepsilon>0$, take
\[
\begin{aligned}
x_a={}x
+\big[y_{q-1}+y_q-(1+\lambda_j)x_{q-1}
-\lambda_j x_q\big]e_{q-1}+\big[(1+\lambda_j)x_{q-1}
-y_{q-1}+\lambda_jx_q-y_q\big]e_q.
\end{aligned}
\]
By straightforward computation‌, we derive‌
\begin{equation*}
\begin{aligned}
&\left|\langle x_a-x,x_a^*\rangle\right|\\
=&\left|y_{q-1}+y_q-(1+\lambda_j)x_{q-1}
-\lambda_j x_q+(1+\lambda_j)x_{q-1}
-y_{q-1}+\lambda_jx_q-y_q\right|\\
=&0<\varepsilon,
\end{aligned}
\end{equation*}
and
\begin{equation*}
\begin{aligned}
\left|\langle T(x_a)-y,x_a^*\rangle\right|=&\left|\langle A(x_a)-y,x_a^*\rangle\right|\\
=&\left|(y_{q-1}-\lambda_j x_{q-1}+y_q-\lambda_j x_q)\lambda_j+y_{q-1}-\lambda_j x_{q-1}+y_q-\lambda_j x_q\right.\\
&\left.-y_{q-1}-y_q+[(1+\lambda_j)x_{q-1}-y_{q-1}+(1+\lambda_j)x_q-y_q]\lambda_j\right|\\
=&0<\varepsilon.
\end{aligned}
\end{equation*}
Therefore, take $m=1$, we have $T^m(p_{x_a^*}(x,\varepsilon))\cap p_{x_a^*}(y,\varepsilon)\neq\emptyset$, and thus $T$ is weakly transitive in weak topology.

(ii) Take $x_b^*=e_{q}\in\mathbb{R}^{n*}\backslash\{0\}$. If $|\lambda_j|>1$, then choose $x_b=4e_{q},y_b=2e_{q}\in \mathbb{R}^n, \text{ and } \varepsilon_a=|x_b^*|$.  With the similar argument in Theorem \ref{th2}(ii), it is easy to see that $T^m(P_{x_b^*}(x_b,\varepsilon_a))\cap P_{x_b^*}(y_b,\varepsilon_a)=\emptyset$ for any $m\in \mathbb{N}$. Therefore, $T$ is not strongly transitive  in weak topology.

If $|\lambda_j|\leq1$, then take $x_c=2e_{q},y_c=4e_{q}\in  \mathbb{R}^n \text{ and } \varepsilon_a=|x_b^*|$. With the similar argument, it is easy to obtain that $T^m(p_{x_b^*}(x_c,\varepsilon_a))\cap p_{x_b^*}(y_c,\varepsilon_a)=\emptyset$ for any $m\in \mathbb{N}$. Therefore, $T$ is not strongly transitive in weak topology.

\end{proof}

\begin{Theorem}\label{th4}
Let $A$ be the real block-diagonal matrix with nonreal eigenvalues
defined in \eqref{23}, and let $T(x)=Ax$
on $\mathbb R^n$.
Then the linear operator  $T$ is strongly transitive in weak topology for all choices
of the parameters
$r_j>0,\theta_j\in(0,\tfrac12)\cup(\tfrac12,1)$, where $j=1,\ldots,\frac n2$.


\end{Theorem}

\begin{proof}

Let $x^*=(x_1^*,...,x_n^*)^T\in\mathbb{R}^{n*}\setminus\{0\}$.  Without loss of generality, assume that $x_1^*\neq0$.
For arbitrary $x=(x_1,...,x_n)^T$, $y=(y_1,...,y_n)^T\in \mathbb{R}^n$ and $\varepsilon>0$, we will construct
$z=z_1 e_1+z_2 e_2\in \mathbb{R}^n$ such that
\[
\langle z-x,x^*\rangle=0
\text{ and }
\langle Az-y,x^*\rangle=0.
\]
Indeed, these two equations above are equivalent to
$$x_1^*z_1+x_2^*z_2
=\langle x,x^*\rangle \text{ and }(a_1x_1^*+b_1x_2^*)z_1
+(-b_1x_1^*+a_1x_2^*)z_2
=\langle y,x^*\rangle.$$
The determinant of the coefficient matrix is
\[
\begin{aligned}
\Delta=
\begin{vmatrix}
x_1^*&x_2^*\\
a_1x_1^*+b_1x_2^*&-b_1x_1^*+a_1x_2^*
\end{vmatrix}=-b_1\big((x_1^*)^2+(x_2^*)^2\big)\neq0,
\end{aligned}
\]
since \(b_1\neq0\) and \(x_1^*\neq0\).
Therefore, the above system has a unique solution
\((z_1,z_2)^T\in\mathbb R^2\). And thus $z$ exists. Consequently, we have
$p_{x^*}(z-x)=\langle z-x,x^*\rangle=0<\varepsilon$
and
\[
p_{x^*}(Tz-y)=p_{x^*}(Az-y)=\langle Az-y,x^*\rangle=0<\varepsilon.
\]
Taking \(m=1\), we obtain the desired transitivity
condition. Since \(x^*\in\mathbb R^{n*}\setminus\{0\}\)
is arbitrary, the  operator $T$ is strongly transitive in weak topology.

\end{proof}





\begin{Theorem}\label{th3q}
Let $A$ be the matrix defined in \eqref{24},
where at least one complex Jordan block is
nontrivial, and let $T(x)=Ax$ on $\mathbb R^n$.
Then the linear operator  $T$ is strongly transitive in weak topology for all choices
of the parameters
$r_i>0,\theta_i\in(0,\tfrac12)\cup(\tfrac12,1)$, where $i=1,\ldots,t$.


\end{Theorem}

\begin{proof}

The characteristic polynomial of $A$ is
\[
\chi_A(s)=\prod_{j=1}^{t}
\big((s-a_j)^2+b_j^2\big)^{m_j}.
\]
Since $b_j\ne0$ for every $j\in\{1,2,...,t\}$, each factor is strictly positive for
$s\in\mathbb R$. Hence $\chi_A(s)>0$ for all real $s$, and $A^T$
has no real eigenvalues.

Let $x^*=(x_1^*,\ldots,x_n^*)^T\in\mathbb R^{n*}$ be an arbitrary nonzero functional, and $A^Tx^*=(y_1,\ldots,y_n)^T$.
The vectors $x^*$ and $A^Tx^*$ are linearly independent. Indeed, if
$A^Tx^*=c x^*$ for some $c\in\mathbb R$, then $c$ would be a real
eigenvalue of $A^T$, which is impossible. Therefore, there exist distinct
indices $i,j\in\{1,\ldots,n\}$ such that
\[
\Delta:=x_i^*y_j-x_j^*y_i\ne0.
\]
Define the following vector explicitly in terms of the standard basis:
\[
w=-\frac{x_j^*}{\Delta}e_i+
\frac{x_i^*}{\Delta}e_j.
\]
Then
$$\langle w,x^*\rangle=-\frac{x_j^*x_i^*}{\Delta}+\frac{x_i^*x_j^*}{\Delta}=0\text{ and }
\langle Aw,x^*\rangle=\langle w,A^Tx^*\rangle=-\frac{x_j^*y_i}{\Delta}+\frac{x_i^*y_j}{\Delta}=1.
$$
Now let $x,y\in\mathbb R^n$ and $\varepsilon>0$ be arbitrary, and put
$\alpha=\langle y-Ax,x^*\rangle, z=x+\alpha w$.
Using the two identities above, we obtain
$\langle z-x,x^*\rangle
=\alpha\langle w,x^*\rangle=0<\varepsilon$,
and
$$\langle Az-y,x^*\rangle=\langle Ax-y,x^*\rangle
  +\alpha\langle Aw,x^*\rangle=\langle Ax-y,x^*\rangle
  +\langle y-Ax,x^*\rangle=0<\varepsilon.$$
 Taking
$m=1$ in the definition proves that $T$ is strongly transitive in weak topology.

\end{proof}

\begin{Theorem}\label{th3qq}
Let $A$ be the mixed real Jordan matrix defined
in \eqref{25}, and let $T(x)=Ax$ on $\mathbb R^n$.
Then, for every choice of  parameters
$\mu_1,\ldots,\mu_s$, $r_1,\ldots,r_t$ and
$\theta_1,\ldots,\theta_t$,  the linear operator  $T$ is weakly transitive but not strongly
transitive in weak topology.



\end{Theorem}

\begin{proof}
Denote $l=q_1+...+q_s$.
Take $x_a^*=e_{l+1}+e_{l+2}\in\mathbb{R}^{n*}\setminus\{0\}$. For any $x=(x_1,...,x_n)^T$, $y=(y_1,...,y_n)^T\in \mathbb{R}^n$ and $\varepsilon>0$,  we will construct
$z=z_{l+1}e_{l+1}+z_{l+2}e_{l+2}\in \mathbb{R}^n$ such that
\[
\langle z-x,x^*\rangle=0,
\text{ and }
\langle Az-y,x^*\rangle=0.
\]

Indeed, these two equations above are equivalent to
\[
\begin{cases}
z_{l+1}+z_{l+2}
=\langle x,x^*\rangle,\\
(a_1+b_1)z_{l+1}
+(-b_1x_{l+1}^*+a_1x_{l+2}^*)z_{l+2}
=\langle y,x^*\rangle.
\end{cases}
\]
The determinant of the coefficient matrix is
\[
\begin{aligned}
\Delta
&=
\begin{vmatrix}
1&1\\
a_1+b_1&-b_1+a_1
\end{vmatrix}=-2b_1\neq0,
\end{aligned}
\]
since \(b_1\neq0\).
Therefore, the above system has a unique solution
\((z_{l+1},z_{l+2})^T\in\mathbb R^2\). Then $z=z_{l+1}e_{l+1}+z_{l+2}e_{l+2}$ exists.

Consequently,
\[
p_{x_a^*}(z-x)=0<\varepsilon
\]
and
\[
p_{x_a^*}(Tz-y)=p_{x_a^*}(Az-y)=0<\varepsilon.
\]
Taking \(k=1\),
Then it is easy to verify that $|\langle x-x_0,x_a^*\rangle|=0<\varepsilon$ and $|\langle T(x)-y_0,x_a^*\rangle|=0<\varepsilon$.
Therefore, $T$ is weakly transitive  in weak topology.

 Take $x_b^*=e_{q_1}\in\mathbb{R}^{n*}$. If $|\mu_1|>1$, then take $x_a=4e_{q_1}, y_a=2e_{q_1}\in \mathbb{R}^n \text{ and } \varepsilon_a=1$. With the similar argument, it is easy to see that $T^k(p_{x_b^*}(x_a,\varepsilon_a))\cap p_{x_b^*}(y_a,\varepsilon_a)=\emptyset$ for any $k\in \mathbb{N}$. Therefore, $T$ is not strongly transitive  in weak topology.

If $|\mu_1|\leq1$, then take $x_b=2e_{q_1}$, $y_b=4e_{q_1}\in  \mathbb{R}^n$ and $\varepsilon_a=1$. Similarly, it is easy to obtain that $T^k(p_{x_b^*}(x_b,\varepsilon_a))\cap p_{x_b^*}(y_b,\varepsilon_a)=\emptyset$ for any $k\in \mathbb{N}$. Therefore, $T$ is not strongly transitive  in weak topology.


\end{proof}

\section{Density of Periodic Points in Weak Topology}
  
We next investigate the periodic points of the
linear systems associated with the five matrix
classes. In particular, we distinguish between
strong density and weak density of periodic points in weak topology in finite-dimensional Euclidean spaces. The criteria are obtained by checking the corresponding
matrix equations $A^kx=x$ and examining the
resulting coordinate subspaces.

\begin{Theorem}\label{th5}
Let $A$ be the real diagonal matrix defined in
\eqref{21}, and let $T(x)=Ax$ on $\mathbb R^n$.
Then the following statements hold:

(i) If $|\lambda_1|=|\lambda_2|=...=|\lambda_n|=1$, then every point of $\mathbb R^n$
is periodic.  Consequently, the linear operator  $T$ has strongly dense periodic points in weak topology.

(ii) If there exists $i\in \{1,2,...,n\}$ such that $|\lambda_i|\neq1$, then every point $x=x_i e_i\in \mathbb{R}^n$ is not periodic point, where $x_i\in  \mathbb{R}\setminus\{0\}$. Further, the linear operator  $T$ does not have strongly dense periodic points in weak topology.

(iii) If there exists $i\in \{1,2,...,n\}$ such that $|\lambda_i|=1$, then every point $x=x_i e_i\in \mathbb{R}^n$ is periodic point, where $x_i\in  \mathbb{R}$. Further, the linear operator  $T$ has weakly dense periodic points in weak topology.

(iv) If $|\lambda_i|\ne1$ for every
$i\in\{1,\ldots,n\}$, then all points $x=(x_1,...,x_n)^T\in \mathbb{R}^n\setminus\{0\}$ are not periodic points. And hence $T$ the linear operator  $T$ does not have weakly dense periodic points in weak topology.

\end{Theorem}

\begin{proof}
(i) Assume that $\lambda_1=\lambda_2=...=\lambda_n=1$, then the matrix $A=I_n$.
For any $x=(x_1,...,x_n)^T\in  \mathbb{R}^n$, it is clear that $T(x)=A(x)=I_nx=x$, which shows that all points of $ \mathbb{R}^n$ are  fixed points. Therefore, all points of $ \mathbb{R}^n$ are periodic points.  Further, the  operator $T$ has strongly dense periodic points in weak topology.

If there exist $i\in \{1,2,...,n\}$ such that $\lambda_i=-1$, then it follows directly that $A^2=I_n$.
Thus, for any $x=(x_1,..., x_n)^T\in  \mathbb{R}^n$,  we have

 $$T^2(x)=A^2(x)=I_nx=x.$$ Therefore, all points of $ \mathbb{R}^n$ are periodic points.  Further, the  operator $T$ has strongly dense periodic points in weak topology.

(ii) 
Since there exists $i\in \{1,2,...,n\}$ such that $|\lambda_i|\neq1$, then for any $m\in \mathbb{N}$ and any  point $x_a=x_i e_i\in \mathbb{R}^n$, where $x_i\in  \mathbb{R}\setminus\{0\}$, we have 
$$T^m(x_a)=A^m(x_a)=\operatorname{diag}
(\lambda_1^m,\ldots,\lambda_i^m,\ldots,\lambda_n^m)x=\lambda_i^mx_i e_i\neq x_i e_i=x_a.$$ Therefore, all the points $x_a=x_i e_i\in \mathbb{R}^n$ are not periodic points, where $x_i\in  \mathbb{R}\setminus\{0\}$.  
Take nonzero $x_a^*=e_i\in \mathbb{R}^{*n}$, $x_b=e_i\in \mathbb{R}^{n}$ and $\varepsilon_a=\frac{1}{2}$, then for any $x=(x_1,...,x_n)^T\in \mathbb{R}^n$ with $p_{x_a^*}(x-x_b)<\varepsilon_a$  and any $m\in \mathbb{N}$, we have 

 $$T^m(x)=A^m(x)=\operatorname{diag}(\lambda_1^m,\ldots,\lambda_i^m,\ldots,\lambda_n^m)x\neq x,$$ 
which holds due to the fact that $p_{x_a^*}(x-x_b)<\varepsilon_a=\frac{1}{2}$ implies $|x_i-1|\le \frac{1}{2}$.
Therefore, $x$ is not periodic point. Thus, the  operator $T$ does not have strongly dense periodic points in weak topology.

(iii) 
Since there exists $i\in \{1,2,...,n\}$ such that $\lambda_i=1$, then for all the points $x_c=x_i e_i$, where $x_i\in  \mathbb{R}$, we have $$T(x_c)=A(x_c)=\operatorname{diag}
(\lambda_1,\ldots,\lambda_i,\ldots,\lambda_n)x_i e_i=\lambda_ix_i e_i=x_i e_i=x_c.$$ Therefore, all the points $x_c=x_i e_i\in\mathbb{R}^{n}$ are periodic points, where $x_i\in  \mathbb{R}$.  Now, take nonzero $x_b^*=e_i\in \mathbb{R}^{n*}$, for any $x=(x_1,...,x_n)^T\in  \mathbb{R}^n$ and for any $\varepsilon>0$, one can easily check that the point $y=x_i e_i\in \mathbb{R}^{n}$ is periodic, besides, it follows directly that $p_{x_b^*}(x-y)=0<\varepsilon$, therefore, the  operator $T$ has weakly dense periodic points in weak topology.

If there exists $i\in \{1,2,...,n\}$ such that $\lambda_i=-1$, then we have
\[
A^2=\operatorname{diag}
(\lambda_1^2,\ldots,\lambda_i^2,\ldots,\lambda_n^2).
\]
where $\lambda_i^2=1$.

For all the points $x_c=x_i e_i\in\mathbb{R}^{n}$, where $x_i\in  \mathbb{R}$, we have $$T^2(x_c)=A^2(x_c)=\operatorname{diag}
(\lambda_1^2,\ldots,\lambda_i^2,\ldots,\lambda_n^2)x_i e_i=\lambda_i^2x_i e_i=x_i e_i=x_c.$$ Therefore, all the points $x_c=x_i e_i\in\mathbb{R}^{n}$ are periodic points, where $x_i\in  \mathbb{R}$.  Take nonzero $x_a^*= e_i\in \mathbb{R}^{n*}$, for any $x\in  \mathbb{R}^n$ and for any $\varepsilon>0$, take the point $y=x_i e_i\in \mathbb{R}^{n}$, then it is easy to see that $y$ is periodic point and $p_{x^*}(x-y)=0<\varepsilon$, therefore, the  operator $T$ has weakly dense periodic points in weak topology.

(iv) If $|\lambda_i|\neq1$ for any $i\in \{1,2,...,n\}$, then the matrix
\[
A=\operatorname{diag}
(\lambda_1,\ldots,\lambda_i,\ldots,\lambda_n).
\]
where $|\lambda_i|\neq 1$ for any $i=1,2,...,n$. For any $x_d=(x_1,...,x_i,...,x_n)^T\in \mathbb{R}^n\setminus\{0\}$ and any $m\in \mathbb{N}$, we have 

 $$T^m(x_d)=A^m(x_d)=\operatorname{diag}(\lambda_1^m,\ldots,\lambda_i^m,\ldots,\lambda_n^m)x_d\neq x_d.$$ Therefore, $x_d$ is not periodic point. Further, the  operator $T$ does not have weakly dense periodic points in weak topology. Besides, it is obvious that $(0,...,0)^T\in  \mathbb{R}^n$ is periodic point.

\end{proof}

\begin{Theorem}\label{th6}
Let $A$ be the real Jordan matrix defined in
\eqref{22}, with at least one nontrivial Jordan
block, and let $T(x)=Ax$ on $\mathbb R^n$.
Then the following statements hold:

(i) The linear operator  $T$ never has a strongly dense set of
periodic points in weak topology, regardless
of the values of $\lambda_1,...,\lambda_r$.

(ii) If there is $l\in\{1,2,...,r\}$ such that $|\lambda_l|=1$, then the linear operator  $T$ has weakly dense periodic points in weak topology.

(iii) If $|\lambda_l|\neq1$  for every $l\in\{1,2,...,r\}$, then the linear operator  $T$ does not have weakly dense periodic points in weak topology.

\end{Theorem}

\begin{proof}

(i) Since there is $j\in\{1,2,...,r\}$ such that $m_j\ge2$. Then 

$$
J_{m_j}(\lambda_j )=\begin{pmatrix} \lambda_j & 1 & & &\\ & \lambda_j & 1 & & \\ & & \ddots & \ddots & & \\ & & & \lambda_j & 1\\ & & & & \lambda_j \end{pmatrix}_{m_j\times m_j}.
$$
Note that by (\ref{kci}), for any $k\in \mathbb{N}$, we have
$$
J_{m_j}^k(\lambda_j )=\begin{pmatrix} \lambda_j^k & C_k^1\lambda_j^{k-1} & C_k^2\lambda_j^{k-2} & \ddots & C_k^{m_j-1}\lambda_j^{k-m_j+1}\\ &  \lambda_j^k & C_k^1\lambda_j^{k-1} & \ddots & C_k^{m_j-2}\lambda_j^{k-m_j+2} \\ & & \ddots & \ddots & & \\ & & & \lambda_j^k & C_k^1\lambda_j^{k-1}\\ & & & & \lambda_j^k \end{pmatrix}_{m_j\times m_j}.
$$

Denote $q=m_1+...+m_j$.

If $|\lambda_j|\neq1$, then for any $x=(x_1,...,\underset{q\text{-th}}{x_q},...,x_n)^T\in\mathbb{R}^n$ with $x_q\neq0$ and any $k\in \mathbb{N}$, we have

\begin{equation*}
\begin{aligned}
J_{m_j}^k(\lambda_j )(x')&=\begin{pmatrix} \lambda_j^k & C_k^1\lambda_j^{k-1} & C_k^2\lambda_j^{k-2} & \ddots & C_k^{m_j-1}\lambda_j^{k-m_j+1}\\ &  \lambda_j^k & C_k^1\lambda_j^{k-1} & \ddots & C_k^{m_j-2}\lambda_j^{k-m_j+2} \\ & & \ddots & \ddots & & \\ & & & \lambda_j^k & C_k^1\lambda_j^{k-1}\\ & & & & \lambda_j^k \end{pmatrix}\begin{pmatrix} x_{q-m_{j}+1} \\ x_{q-m_{j}+2} \\ \vdots \\ x_{q-1} \\x_q \end{pmatrix}\\
&=\begin{pmatrix} * \\ \vdots \\ \vdots \\ *  \\\lambda_j^kx_p \end{pmatrix}\neq \begin{pmatrix} x_{q-m_{j-1}} \\ x_{q-m_{j-1}+1} \\ \vdots \\ x_{q-1} \\x_q \end{pmatrix}=x',
\end{aligned}
\end{equation*}
where $x'=(x_{q-m_{j}+1},x_{q-m_{j}+2},...,x_q)^T\in\mathbb{R}^{m_j}$. Further, we have $T^m(x)=A^m(x)\neq x$.

If $|\lambda_j|=1$, then for any $x=(x_1,...,\underset{q\text{-th}}{x_q},...,x_n)^T\in\mathbb{R}^n$ with $x_q\neq0$ and any $k\in \mathbb{N}$, we have
\begin{equation*}
\begin{aligned}
J_{m_j}^k(\lambda_j )(x')&=\begin{pmatrix} \lambda_j^k & C_k^1\lambda_j^{k-1} & C_k^2\lambda_j^{k-2} & \ddots & C_k^{m_j-1}\lambda_j^{k-m_j+1}\\ &  \lambda_j^k & C_k^1\lambda_j^{k-1} & \ddots & C_k^{m_j-2}\lambda_j^{k-m_j+2} \\ & & \ddots & \ddots & & \\ & & & \lambda_j^k & C_k^1\lambda_j^{k-1}\\ & & & & \lambda_j^k \end{pmatrix}\begin{pmatrix} x_{q-m_{j}+1} \\ x_{q-m_{j}+2} \\ \vdots \\ x_{q-1} \\x_q \end{pmatrix}\\
&\neq \begin{pmatrix} x_{q-m_{j}+1} \\ x_{q-m_{j}+2} \\ \vdots \\ x_{q-1} \\x_q \end{pmatrix}=x',
\end{aligned}
\end{equation*}
Again, we have $T^k(x)=A^k(x)\neq x$.

Combining the two cases, we take $x_a^*=e_q\in\mathbb{R}^{n*}\setminus\{0\}$, the point $x_a=e_q\in\mathbb{R}^{n}$ and $\varepsilon_a=\frac{1}{2}$. Then for any $x=(x_1,...,x_n)^T\in \mathbb{R}^n$ with $p_{x_a^*}(x-x_a)<\varepsilon_a$  and any $k\in \mathbb{N}$, we have $T^k(x)=A^k(x)\neq x$. Therefore, $x$ is not periodic point. Thus, the  operator $T$ does not have strongly dense periodic points in weak topology.

(ii) If there is $l\in\{1,2,...,r\}$ such that $|\lambda_l|=1$, then for any point $x_b=x_{t+1}e_{t+1}\in\mathbb{R}^n$, where $t=m_1+m_2+...+m_{l-1}$ and $x_{t+1}\in  \mathbb{R}$, we have 
$$T^2(x_b)=A^2(x_b)=\operatorname{diag}\big(
J_{m_1}^2(\lambda_1),\ldots,
 J_{m_r}^2(\lambda_r)
\big)x_b=x_b.$$ Therefore, every point $x_b=x_{t+1}e_{t+1}\in\mathbb{R}^n$ are periodic points, where $x_{t+1}\in  \mathbb{R}$.  Take nonzero $x_b^*=e_{t+1}\in \mathbb{R}^{n*}$, for any $x=(x_1,...,x_n)^T\in  \mathbb{R}^n$ and for any $\varepsilon>0$, take periodic point $y=e_{t+1}\in \mathbb{R}^{n}$, then it follows directly that $p_{x^*}(x-y)=0<\varepsilon$. Therefore, the  operator $T$ has weakly dense periodic points in weak topology.

(iii) If for all $j\in\{1,2,...,r\}$ $|\lambda_j|\neq1$. Then with the similar argument, it is easy to see that for any point $x_c=(x_1,...,x_n)^T\in\mathbb{R}^n\setminus\{0\}$ and any  $k\in \mathbb{N}$, we have 
$$
T^k(x_c)=\operatorname{diag}\big(
J_{m_1}^k(\lambda_1),\ldots,
 J_{m_r}^k(\lambda_r)
\big)x_c\neq x_c,$$ 
Therefore, all points of $\mathbb{R}^n$ are not periodic points except for $(0,...,0)^T$.  Therefore, the  operator $T$ does not have weakly dense periodic points in weak topology.

\end{proof}

\begin{Theorem}\label{th61q}
Let $A$ be the real block-diagonal matrix with nonreal eigenvalues
defined in \eqref{23}, and let $T(x)=Ax$
on $\mathbb R^n$. Then the following statements hold:

(i) If $\theta_j$ is a rational number and $r_j=1$ for every $j\in\{1,2,...,\frac{n}{2}\}$, then every point of $\mathbb R^n$ are periodic points. Consequently, the linear operator  $T$ has strongly dense periodic points in weak topology.

(ii) If there exists $j\in\{1,2,...,\frac{n}{2}\}$ such that $\theta_j$ is an irrational number or $r_j\neq1$, then the linear operator  $T$ does not have  strongly dense periodic points in weak topology.

(iii) If there exists $i\in\{1,2,...,\frac{n}{2}\}$ such that $\theta_i$ is a rational number and $r_i=1$, then the linear operator  $T$ has weakly dense periodic points in weak topology.

(iv) If for every $i\in\{1,2,...,\frac{n}{2}\}$, $\theta_i$ is an irrational number or  $r_i\neq 1$, then the linear operator  $T$ does not have weakly dense periodic points in weak topology.

\end{Theorem}

\begin{proof}
 
(i) A direct computation shows that for any $m\in \mathbb{N}$ and any $j\in\{1,2,...,\frac{n}{2}\}$,  one obtains
$$
D^m(\lambda_j)=\left({\begin{array}{cc}
cos2\pi m\theta_j&-sin2\pi m\theta_j\\
sin2\pi m\theta_j&cos2\pi m\theta_j\\
\end{array}}\right)\left({\begin{array}{cc}
r_j^m&0\\
0&r_j^m\\
\end{array}}\right).
$$
Since each $\theta_j$ is rational number and $r_j=1$, where $j\in\{1,2,...,\frac{n}{2}\}$, there exists a $k\in \mathbb{N}$ such that $k\theta_j\in \mathbb{N}$ for each $j\in\{1,2,...,\frac{n}{2}\}$, hence, we have $cos2\pi k\theta_j=1$ and $sin2\pi k\theta_j=0$. Then, for each  $j\in\{1,2,...,\frac{n}{2}\}$, we have
$$
D^k(\lambda_j)=\left({\begin{array}{cc}
1&0\\
0&1\\
\end{array}}\right)\left({\begin{array}{cc}
1&0\\
0&1\\
\end{array}}\right)=\left({\begin{array}{cc}
1&0\\
0&1\\
\end{array}}\right)=I_2.
$$
Thus, 
$$A^k=I_n.$$

For any $x=(x_1,...,x_n)^T\in\mathbb{R}^n$, we have
$$T^k(x)=A^k(x)=I_nx=x.$$
Therefore,  all points of $R^n$ are periodic points. Further, the  operator $T$ has strongly dense periodic points in weak topology.

(ii) If there exists $j\in\{1,2,...,\frac{n}{2}\}$ such that $\theta_j$ is an irrational number or $r_j\neq1$. Then for any $m\in \mathbb{N}$,
\begin{equation*}
\begin{aligned}
D^m(\lambda_j)=\left({\begin{array}{cc}
cos2\pi m\theta_j&-sin2\pi m\theta_j\\
sin2\pi m\theta_j&cos2\pi m\theta_j\\
\end{array}}\right)\left({\begin{array}{cc}
r_j^m&0\\
0&r_j^m\\
\end{array}}\right)\neq \left({\begin{array}{cc}
1&0\\
0&1\\
\end{array}}\right).
\end{aligned}
\end{equation*}
Therefore, for any $x_a=x_{2j}e_{2j}\in \mathbb{R}^{n}$ with $x_{2j}\in \mathbb{R}\backslash \{0\}$ and any $m\in \mathbb{N}$, we have 
$$A^m(x_a)=\operatorname{diag}\big(
D^m(\lambda_1),\ldots,D^m(\lambda_{\frac{n}{2}})
\big)x_{2j}e_{2j}\neq x_{2j}e_{2j}=x_a,$$
which shows that any $x_a=x_{2j}e_{2j}$ are not periodic point.
Now, take nonzero $x_a^*=e_{2j}\in \mathbb{R}^{n*}$, $x_b=e_{2j}\in \mathbb{R}^{n}$ and $\varepsilon=\frac{1}{2}$, then for any $x=(x_1,...,x_n)^T\in \mathbb{R}^n$ with $p_{x_a^*}(x-x_b)<\varepsilon$  and any $m\in \mathbb{N}$, we have 

 $$T^m(x)=A^m(x)=\operatorname{diag}\big(
D^m(\lambda_1),\ldots,D^m(\lambda_{\frac{n}{2}})
\big)x\neq x.$$ Therefore, $x$ is not periodic point. With the similar argument, the  operator $T$ does not have strongly dense periodic points in weak topology.

(iii)  If there exists $i\in \{1,2,...,\frac{n}{2}\}$ such that $\theta_i$ is a rational number and $r_i=1$, by the proof of (i), there exists $k\in \mathbb{N}$ such that 
$$
D(\lambda_i)^k=I_2.
$$
		For all the points $x_d=x_{2i}e_{2i}\in\mathbb{R}^{n}$, where $x_{2i}\in  \mathbb{R}$, we have $$T^k(x_d)=A^k(x_d)=\operatorname{diag}\big(
D^k(\lambda_1),\ldots,I_2,\ldots,
D^k(\lambda_{\frac{n}{2}})
\big)x_d=x_d.$$ 
Therefore, all the points $x_d=x_{2i}e_{2i}$ are periodic points, where $x_{2i}\in  \mathbb{R}$.  Take nonzero $x_b^*=e_{2i}\in \mathbb{R}^{n*}$, for any $x=(x_1,...,x_n)^T\in  \mathbb{R}^n$ and for any $\varepsilon>0$, take periodic point $y=x_{2i}e_{2i}\in \mathbb{R}^{n}$, then it is easy to see that $p_{x^*}(x-y)=0<\varepsilon$, therefore, the  operator $T$ has weakly dense periodic points in weak topology.

(iv) If for any $i\in \{1,2,...,\frac{n}{2}\}$, we have that $|\lambda_i|\neq1$ or $\theta_i$ is irrational number, then for any $m\in \mathbb{N}$ and any $i\in \{1,2,...,\frac{n}{2}\}$, $D(\lambda_i)^m\neq I_2$. Therefore, for any $x=(x_1,...,x_n)^T\in \mathbb{R}^n\setminus\{0\}$ and any $m\in \mathbb{N}$, we have 

 $$T^m(x)=A^m(x)=\operatorname{diag}\big(
D^m(\lambda_1),\ldots,
D^m(\lambda_{\frac{n}{2}})
\big)x\neq x.$$
Therefore, $x$ is not periodic point. Further, the  operator $T$ does not have weakly dense periodic points in weak topology. Besides, it is obvious that $(0,...,0)^T\in  \mathbb{R}^n$ is periodic point.

\end{proof}




\begin{Theorem}\label{th7}
Let $A$ be the real matrix defined in \eqref{24},
where at least one complex Jordan block is
nontrivial, and let $T(x)=Ax$ on $\mathbb R^n$. Then the following statements hold:

(i) The linear operator  $T$ never has strongly dense periodic points in weak topology, regardless
of the values of $r_1,\ldots,r_t$ and
$\theta_1,\ldots,\theta_t$.

(ii) If there is an $i\in\{1,2,...,t\}$ such that $|r_i|=1$ and $\theta_i$ is a rational number, then the linear operator  $T$ has weakly dense periodic points in weak topology.

(iii) If for every $i\in\{1,2,...,t\}$, $\theta_i$ is an irrational number or  $r_i\neq 1$, then the linear operator  $T$ does not have weakly dense periodic points in weak topology.

\end{Theorem}

\begin{proof}
The proof is similar to the proof of Theorem \ref{th6}.

(i) Since there is a $j\in\{1,2,...,t\}$ such that $m_j\ge2$. Then 

$$
 \mathcal J_{m_j}(\lambda_j)=\begin{pmatrix} D(\lambda_j) & I_2 & & &\\ & D(\lambda_j) & I_2 & & \\ & & \ddots & \ddots & & \\ & & & D(\lambda_j) & I_2\\ & & & & D(\lambda_j) \end{pmatrix}_{2m_j\times 2m_j}.
$$

By calculation, for any $k\in \mathbb{N}$, we have 
$$
\mathcal J_{m_j}^k(\lambda_j)=\begin{pmatrix} D(\lambda_j)^k & C_k^1D(\lambda_j)^{k-1} & C_k^2D(\lambda_j)^{k-2} & \cdots & C_k^{m_j-1}D(\lambda_j)^{k-m_j+1}\\ &  D(\lambda_j)^k & C_k^1D(\lambda_j)^{k-1} & \cdots & C_k^{m_j-2}D(\lambda_j)^{k-m_j+2} \\ & & \ddots & \ddots & & \\ & & & D(\lambda_j)^k & C_k^1D(\lambda_j)^{k-1}\\ & & & & D(\lambda_j)^k \end{pmatrix}_{2m_j\times 2m_j}.
$$
Denote $q=2(m_1+...+m_j)$.

	If $|\lambda_j|\neq1$ (i.e. $|r_j|\neq1$), then for any $k\in \mathbb{N}$, one has $D(\lambda_j)^k\neq I_2$. Hence, for any $x=(x_1,...,\underset{q-1\text{-th}}{x_{q-1}},\underset{q\text{-th}}{x_q},...,x_n)^T\in\mathbb{R}^n$ with $x_{q-1}^2+x_q^2\neq0$ and any $k\in \mathbb{N}$, we have

\begin{equation*}
\begin{aligned}
&\mathcal J_{m_j}^k(\lambda_j)(x')\\
=&\begin{pmatrix} D(\lambda_j)^k & C_k^1D(\lambda_j)^{k-1} & C_k^2D(\lambda_j)^{k-2} & \cdots & C_k^{m_j-1}D(\lambda_j)^{k-m_j+1}\\ &  D(\lambda_j)^k & C_k^1D(\lambda_j)^{k-1} & \cdots & C_k^{m_j-2}D(\lambda_j)^{k-m_j+2} \\ & & \ddots & \ddots & & \\ & & & D(\lambda_j)^k & C_k^1D(\lambda_j)^{k-1}\\ & & & & D(\lambda_j)^k \end{pmatrix}\begin{pmatrix} x_{q-2m_{j}+1} \\  \\ \vdots \\  \\x_q \end{pmatrix}\\
=&\begin{pmatrix} * \\ \vdots \\ \vdots \\  * \\D(\lambda_j)^ky \end{pmatrix}\neq \begin{pmatrix} x_{q-2m_{j}+1} \\  \\ \vdots \\  \\y \end{pmatrix}=x',
\end{aligned}
\end{equation*}
where $x'=(x_{q-2m_{j}+1},x_{q-2m_{j}+2},...,x_q)^T\in\mathbb{R}^{2m_j}$ and $y=(x_{q-1},x_q)^T\in\mathbb{R}^2$. Therefore, we get that $T^k(x)=A^k(x)\neq x$.

If $|\lambda_j|=1$, note that $D(\lambda_j)$ is a rotational scaling matrix, then for any $x=(x_1,...,\underset{q-1\text{-th}}{x_{q-1}},\underset{q\text{-th}}{x_q},...,x_n)^T\in\mathbb{R}^n$ with $x_{q-1}^2+x_q^2\neq0$ and any $k\in \mathbb{N}$, we have
\begin{equation*}
\begin{aligned}
&\mathcal J_{m_j}^k(\lambda_j)(x')\\
=&\begin{pmatrix} D(\lambda_j)^k & C_k^1D(\lambda_j)^{k-1} & C_k^2D(\lambda_j)^{k-2} & \cdots & C_k^{m_j-1}D(\lambda_j)^{k-m_j+1}\\ &  D(\lambda_j)^k & C_k^1D(\lambda_j)^{k-1} & \cdots & C_k^{m_j-2}D(\lambda_j)^{k-m_j+2} \\ & & \ddots & \ddots & & \\ & & & D(\lambda_j)^k & C_k^1D(\lambda_j)^{k-1}\\ & & & & D(\lambda_j)^k \end{pmatrix}\begin{pmatrix} x_{q-2m_{j}+1} \\  \\ \vdots \\  \\x_q \end{pmatrix}\\
\neq& \begin{pmatrix} x_{q-2m_{j}+1} \\  \\ \vdots \\  \\x_q \end{pmatrix}=x',
\end{aligned}
\end{equation*}
where $x'=(x_{q-2m_{j}+1},x_{q-2m_{j}+2},...,x_q)^T$. Again, we have $T^k(x)=A^k(x)\neq x$.

Next, take $x_a^*=e_q\in\mathbb{R}^{n*}\setminus\{0\}$, $x_a=e_q\in\mathbb{R}^{n}$ and $\varepsilon=\frac{1}{2}$. Then for any $x=(x_1,...,x_n)^T\in \mathbb{R}^n$ with $p_{x^*}(x-x_a)<\varepsilon$  and any $k\in \mathbb{N}$, we have $T^k(x)=A^k(x)\neq x$. Therefore, $x$ is not periodic point. Further, the  operator $T$ does not have strongly dense periodic points in weak topology.

(ii) If there is $i\in\{1,2,...,t\}$ such that $|r_i|=1$ and $\theta_i$ is a rational number,  then there exists a $k\in \mathbb{N}$ such that $k\theta_i\in \mathbb{N}$, hence, we have $cos2\pi k\theta_i=1$ and $sin2\pi k\theta_i=0$. Then, we obtain
$$
D^k(\lambda_i)=\left({\begin{array}{cc}
1&0\\
0&1\\
\end{array}}\right)\left({\begin{array}{cc}
1&0\\
0&1\\
\end{array}}\right)=\left({\begin{array}{cc}
1&0\\
0&1\\
\end{array}}\right).
$$
Thus, for all the points $x_b={x_u}e_u\in\mathbb{R}^n$, where $u=2(m_1+...+m_{i-1})+1$ and $x_u\in  \mathbb{R}$, we have $$T^k(x_b)=A^k(x_b)=x_b.$$ Therefore, all the points $x_b={x_u}e_u$ are periodic points, where $x_u\in  \mathbb{R}$.  Take nonzero $x^*=e_u\in \mathbb{R}^{n*}$, for any $x=(x_1,...,x_n)^T\in  \mathbb{R}^n$ and for any $\varepsilon>0$, take periodic point $y={x_u}e_u\in \mathbb{R}^{n}$, then it is easy to see that $p_{x^*}(x-y)=0<\varepsilon$. Therefore, the  operator $T$ has weakly dense periodic points in weak topology.

(iii) If for all $i\in\{1,2,...,t\}$ either $|r_i|\neq1$ or $\theta_i$ is an irrational number, by Theorem \ref{th61q}(ii), for any $k\in \mathbb{N}$, $D^k(\lambda_j)\neq I_2$. Thus, for any  $k\in \mathbb{N}$, we have 

$$
\mathcal J_{m_i}^k(\lambda_i)=\begin{pmatrix} D(\lambda_i)^k & C_k^1D(\lambda_i)^{k-1} & C_k^2D(\lambda_i)^{k-2} & \cdots & C_k^{m_i-1}D(\lambda_i)^{k-m_i+1}\\ &  D(\lambda_i)^k & C_k^1D(\lambda_i)^{k-1} & \cdots & C_k^{m_i-2}D(\lambda_i)^{k-m_i+2} \\ & & \ddots & \ddots & & \\ & & & D(\lambda_i)^k & C_k^1D(\lambda_i)^{k-1}\\ & & & & D(\lambda_i)^k \end{pmatrix}_{2m_i\times 2m_i}.
$$
It is straightforward to verify that  for any $i\in\{1,2,...,t\}$, any $y=(y_1,...,y_{m_i})^T\in\mathbb{R}^{m_i}\backslash\{0\}$ and any  $k\in \mathbb{N}$, we have
$\mathcal J_{m_i}^k(\lambda_i)(y)\neq y$.
Thus, for any point $x=(x_1,...,x_n)^T\in\mathbb{R}^n\backslash\{0\}$ and any  $k\in \mathbb{N}$, we have 
$$
A^k(x)=\operatorname{diag}\big(
\mathcal J_{m_1}^k(\lambda_1),\ldots,
\mathcal J_{m_r}^k(\lambda_r)
\big)x\neq x,$$ 
Therefore, all points of $\mathbb{R}^n$ are not periodic points except for $(0,...,0)^T$.  Therefore, the  operator $T$ does not have weakly dense periodic points in weak topology. Besides, it is clear that $(0,...,0)^T$ is periodic point.

\end{proof}

\begin{Theorem}\label{th3qq1}
Let $A$ be the mixed real Jordan matrix defined
in \eqref{25}, and let $T(x)=Ax$ on $\mathbb R^n$. Then the following statements hold:


(i) If $|\mu_1|=|\mu_2|=...=|\mu_s|=|r_1|=|r_2|=...=|r_t|=1$, all $\theta_1,\theta_2,...,\theta_t$ are rational numbers, and all Jordan blocks are of order one (i.e. $q_1=...=q_s=m_1=..=m_t=1$), then the linear operator  $T$ has strongly dense periodic points in weak topology.

(ii) If there is an $i\in\{1,2,...,s\}$ such that $|\mu_i|\neq 1$ or there is an $i\in\{1,2,...,t\}$ such that $|r_i|\neq 1$ or $\theta_i$ is an irrational number, or there is a Jordan block of order at least two (i.e. there is $i\in\{1,2,...,s\}$ such that $q_i\ge 2$ or there is $i\in\{1,2,...,t\}$ such that $m_i\ge 2$), then the linear operator  $T$ does not have strongly dense periodic points in weak topology.

(iii) If there is an $i\in\{1,2,...,s\}$ such that $|\mu_i|=1$ or there is an $i\in\{1,2,...,t\}$ such that $|r_i|=1$ and $\theta_i$ is a rational number, then the linear operator  $T$ has weakly dense periodic points in weak topology.

(iv) If for every $i\in\{1,2,...,s\}$, $|\mu_i|\neq 1$, and for every $i\in\{1,2,...,t\}$, $|r_i|\neq 1$ or  $\theta_i$ is an irrational number, then the linear operator  $T$ does not have weakly dense periodic points in weak topology.

\end{Theorem}

\begin{proof}
 
(i) Suppose that  all Jordan blocks have order one, then the matrix
$$
A=\operatorname{diag}\big(
\mu_1,\ldots,
\mu_s,D(\lambda_1),\ldots,D(\lambda_t)
\big).
$$

Since every $\theta_i$ is a rational number and every $r_i=1$, where $i\in\{1,2,...,t\}$, following the proof of Theorem \ref{th61q}(i), there exists a $k\in \mathbb{N}$ such that $k\theta_i\in \mathbb{N}$ for each $i\in\{1,2,...,t\}$. Then for every $i\in\{1,2,...,t\}$,
$$
D(\lambda_i)^k=\left({\begin{array}{cc}
1&0\\
0&1\\
\end{array}}\right)\left({\begin{array}{cc}
1&0\\
0&1\\
\end{array}}\right)=\left({\begin{array}{cc}
1&0\\
0&1\\
\end{array}}\right).
$$
Further, $D(\lambda_i)^{2k}=I_2$. Besides, since  $|\mu_1|=|\mu_2|=...=|\mu_s|=1$, we have 
\[
A^{2k}=
\operatorname{diag}\big(
J_{q_1}^{2k}(\mu_1),\ldots,J_{q_s}^{2k}(\mu_s),
\mathcal J_{m_1}^{2k}(\lambda_1),\ldots,
\mathcal J_{m_t}^{2k}(\lambda_t)
\big)=I_n.
\]

Therefore, for any $x=(x_1,...,x_n)^T\in\mathbb{R}^n$, $$T^{2k}(x)=A^{2k}(x)=I_nx=x.$$
Thus,  all points of $R^n$ are periodic points. Further, the  operator $T$ has strongly dense periodic points in weak topology.

(ii)  If there is an $i\in\{1,2,...,s\}$ such that $|\mu_i|\neq 1$. Then  for any $k\in \mathbb{N}$,
$\mu_i^k\neq 1$.
By the proof of Theorem \ref{th6}, for any $k\in \mathbb{N}$,
$$
J_{q_i}^k(\mu_i)=\begin{pmatrix} \mu_i^k & C_k^1\mu_i^{k-1} & C_k^2\mu_i^{k-2} & \ddots & C_k^{q_i-1}\mu_i^{k-q_i+1}\\ &  \mu_i^k & C_k^1\mu_i^{k-1} & \ddots & C_k^{q_i-2}\mu_i^{k-q_i+2} \\ & & \ddots & \ddots & & \\ & & & \mu_i^k & C_k^1\mu_i^{k-1}\\ & & & & \mu_i^k \end{pmatrix}_{q_i\times q_i}.
$$

Denote $u=q_1+...+q_i$.
Now, take nonzero $x_a^*=e_u\in \mathbb{R}^{n*}$, $x_a=e_u\in \mathbb{R}^{n}$ and $\varepsilon_a=\frac{1}{2}$, then for any $x=(x_1,...,x_n)^T\in \mathbb{R}^n$ with $p_{x_a^*}(x-x_0)<\varepsilon$  and any $k\in \mathbb{N}$, we have 

 $$T^k(x)=A^k(x)=\operatorname{diag}\big(
J_{q_1}^k(\mu_1),\ldots,
J_{q_s}^k(\mu_s),\mathcal J_{m_1}^k(\lambda_1),\ldots,\mathcal J_{m_t}^k(\lambda_t)
\big)x\neq x.$$
 Therefore, $x$ is not periodic point. Further, the  operator $T$ does not have strongly dense periodic points in weak topology.

If there exists an $i\in\{1,2,...,t\}$ such that $\theta_i$ is an irrational number or $r_i\neq1$. Then by the proof of Theorem \ref{th61q}, for any $k\in \mathbb{N}$,
\begin{equation*}
\begin{aligned}
D(\lambda_i)^k=\left({\begin{array}{cc}
cos2\pi k\theta_i&-sin2\pi k\theta_i\\
sin2\pi k\theta_i&cos2\pi k\theta_i\\
\end{array}}\right)\left({\begin{array}{cc}
r_i^k&0\\
0&r_i^k\\
\end{array}}\right)\neq \left({\begin{array}{cc}
1&0\\
0&1\\
\end{array}}\right).
\end{aligned}
\end{equation*}

Denote $v=q_1+...+q_s+2(m_1+...+m_i)$.

Therefore, take nonzero $x_b^*=e_v\in \mathbb{R}^{n*}$, $x_0=e_v\in \mathbb{R}^{n}$ and $\varepsilon_a=\frac{1}{2}$, then for any $x=(x_1,...,x_n)^T\in \mathbb{R}^n$ with $p_{x_b^*}(x-x_0)<\varepsilon$  and any $k\in \mathbb{N}$, we have 

$$T^k(x)=A^k(x)=\operatorname{diag}\big(
J_{q_1}^k(\mu_1),\ldots,
J_{q_s}^k(\mu_s),\mathcal J_{m_1}^k(\lambda_1),\ldots,\mathcal J_{m_t}^k(\lambda_t)
\big)x\neq x.$$
 Therefore, $x$ is not periodic point. Further, the  operator $T$ does not have strongly dense periodic points in weak topology.

If there is a Jordan block of order at least two,  let 
$$
B=\begin{pmatrix} \mathcal J_{m_1}(\lambda_1) & & \\ & \ddots & \\ & & \mathcal J_{m_t}(\lambda_t) \end{pmatrix}_{(n-w)\times (n-w)},
$$
and
$$
C=\begin{pmatrix}J_{q_1}(\mu_1) & & \\ & \ddots & \\ & & J_{q_s}(\mu_s) \end{pmatrix}_{w\times w},
$$
where $w=q_1+...+q_s$. The restriction of $T$ in the matrix
$C$ is represented by $T|_C$. More precisely, we define
$T|_C:\mathbb R^w\to\mathbb R^w$ by $T|_C(x)=Cx$ for $x\in\mathbb R^w$.
Thus, for every $x\in\mathbb R^w$, $T(x,0,...,0)=(Cx,0,...,0)$.
When there is an $i\in\{1,2,...,s\}$ such that $q_i\ge 2$, by Theorem \ref{th6}, the  operator $T|_C$ does not have strongly dense periodic points in weak topology. Therefore, there are $x_C^*\in\mathbb{R}^{w*}\setminus\{0\}$, the point $x_C\in\mathbb{R}^{w}$ and $\varepsilon_C>0$ such that for any $x_C=(x_C^1,...,x_C^w)^T\in \mathbb{R}^w$ with $p_{x_C^*}(x-x_C)<\varepsilon_C$  and any $k\in \mathbb{N}$, we have $T|_C^k(x)=C^k(x)\neq x$. Thus, take $x_c^*=(x_C^*,0,...0)\in\mathbb{R}^{n*}\setminus\{0\}$, the point $x_c=(x_C,0,...0)\in\mathbb{R}^{n}$ and $\varepsilon_c=\varepsilon_C>0$. For any $x=(x_1,...,x_n)^T\in \mathbb{R}^n$ with $p_{x_c^*}(x-x_c)<\varepsilon_c$  and any $k\in \mathbb{N}$, we have $T^k(x)=A^k(x)\neq x$, the inequality follows due to the fact that $p_{x_c^*}(x-x_c)<\varepsilon_c$ implies $p_{x_C^*}(x-x_C)<\varepsilon_C$ and that $T|_C^k(x)=C^k(x)\neq x$. Therefore,  $x$ is not periodic point. Further, the  operator $T$ does not have strongly dense periodic points in weak topology. 

When there is an $i\in\{1,2,...,t\}$ such that $m_i\ge 2$, by Theorem \ref{th7}, the  operator $T|_B$ does not have strongly dense periodic points in weak topology. Therefore, there are $x_B^*\in\mathbb{R}^{(n-w)*}\setminus\{0\}$, the point $x_B\in\mathbb{R}^{n-w}$ and $\varepsilon_B>0$ such that for any $x_B=(x_B^1,...,x_B^{n-w})^T\in \mathbb{R}^{n-w}$ with $p_{x_B^*}(x-x_B)<\varepsilon_B$  and any $k\in \mathbb{N}$, we have $T|_B^k(x)=B^k(x)\neq x$. Thus, take $x_d^*=(x_B^*,0,...0)\in\mathbb{R}^{n*}\setminus\{0\}$, the point $x_d=(x_B,0,...0)\in\mathbb{R}^{n}$ and $\varepsilon_d=\varepsilon_B>0$. For any $x=(x_1,...,x_n)^T\in \mathbb{R}^n$ with $p_{x_d^*}(x-x_d)<\varepsilon_d$  and any $k\in \mathbb{N}$, we have $T^k(x)=A^k(x)\neq x$, the inequality holds due to the fact that $p_{x_d^*}(x-x_d)<\varepsilon_d$ implies $p_{x_B^*}(x-x_B)<\varepsilon_B$ and that $T|_B^k(x)=B^k(x)\neq x$. Therefore,  $x$ is not periodic point. Further, the  operator $T$ does not have strongly dense periodic points in weak topology.




(iii) If there is an $i\in\{1,2,...,s\}$ such that $|\mu_i|=1$, by Theorem \ref{th5} and Theorem \ref{th6}, $T|_C$ has weakly dense periodic points in weak topology. Therefore, there is a nonzero $x_{ce}^*=(x_1^*,...,x_{w}^*)^T\in \mathbb{R}^{w*}$ such that for any $x_{ce}=(x_1,...,x_{w})^T\in \mathbb{R}^{w}$ and for any $\varepsilon>0$, there is a  periodic point $y_{ce}\in \mathbb{R}^{w}$ satisfying $p_{x_{ce}^*}(x_{ce}-y_{ce})=0<\varepsilon$. Now, take nonzero $x_E^*=(x_1^*,...,x_{p_1}^*,0,...,0)^T\in \mathbb{R}^{n*}$, for any $x=(x_1,...,x_n)^T\in  \mathbb{R}^{n}$ and for any $\varepsilon>0$, the point $y=(y_{ce},0,...,0)\in \mathbb{R}^{n}$ satisfying $p_{x_E^*}(x-y)=p_{x_{ce}^*}(x_{ce}-y_{ce})=0<\varepsilon$. Besides, since $y_{ce}$ is periodic, the point $y=(y_{ce},0,...,0)\in \mathbb{R}^{n}$ is also periodic. Therefore, the  operator $T$ has weakly dense periodic points in weak topology.

If there exists an $i\in\{1,2,...,t\}$ such that $\theta_i$ is a rational number and $r_i=1$, then by Theorem \ref{th61q} ,there exists $k\in \mathbb{N}$ such that 
$$
D(\lambda_i)^k=\left({\begin{array}{cc}
1&0\\
0&1\\
\end{array}}\right).
$$
Put $w_1=q_1+...+q_s+2(m_1+...+m_{i-1})+1$.
For all the points $x_e=x_{w_1}e_{w_1}\in\mathbb{R}^{n}$, where $x_{w_1}\in  \mathbb{R}$, we have 
$$T^k(x)=A^k(x)=\operatorname{diag}\big(
J_{q_1}^k(\mu_1),\ldots,
J_{q_s}^k(\mu_s),\mathcal J_{m_1}^k(\lambda_1),\ldots,\mathcal J_{m_t}^k(\lambda_t)
\big)x\neq x.$$
 Therefore, all the points $x_e=x_{w_1}e_{w_1}$ are periodic points, where $x_i\in  \mathbb{R}$.  Take nonzero $x^*=e_{w_1}\in \mathbb{R}^{n*}$, for any $x=(x_1,...x_n)^T\in  \mathbb{R}^n$ and for any $\varepsilon>0$, take periodic point $y=x_{w_1}e_{w_1}\in \mathbb{R}^{n}$, then it is easy to see that $p_{x^*}(x-y)=0<\varepsilon$, therefore, the  operator $T$ has weakly dense periodic points in weak topology.

(iv) Since for any $i\in\{1,2,...,s\}$ $|\mu_i|\neq 1$ and for any $i\in\{1,2,...,t\}$ either $|r_i|\neq 1$ or  $\theta_i$ is an irrational number, using Theorem \ref{th5}, Theorem \ref{th6}, Theorem \ref{th61q} and Theorem \ref{th7}, we obtain  that for any $x_f=(x_1,...,x_{w})^T\in \mathbb{R}^{w}\backslash\{0\}$, any $x_g=(x_{w+1},...,x_{n})^T\in \mathbb{R}^{n-w}\backslash\{0\}$  and any $k\in \mathbb{N}$, we  have
 $$T|_C^k(x_f)=C^k(x_f)=\begin{pmatrix}  J_{q_1}(\mu_1)^k & & \\ & \ddots & \\ & & J_{q_s}(\mu_s)^k \end{pmatrix}\begin{pmatrix} x_1 \\\\ \vdots \\ \\x_w \end{pmatrix}\neq x_f$$
and 
 $$T|_B^k(x_g)=B^k(x_g)=\begin{pmatrix} \mathcal J_{m_1}(\lambda_1)^k & & \\ & \ddots & \\ & & \mathcal J_{m_t}(\lambda_t)^k \end{pmatrix}\begin{pmatrix} x_{w+1} \\\\ \vdots \\ \\x_n \end{pmatrix}\neq x_g.$$

Therefore, for any $x=(x_1,...,x_n)^T\in \mathbb{R}^n\backslash\{0\}$  and any $k\in \mathbb{N}$, we have 

 $$T^k(x)=A^k(x)=\operatorname{diag}\big(
J_{q_1}^k(\mu_1),\ldots,
J_{q_s}^k(\mu_s),\mathcal J_{m_1}^k(\lambda_1),\ldots,\mathcal J_{m_t}^k(\lambda_t)
\big)x\neq x.$$ Therefore, $x$ is not periodic point. Further, the  operator $T$ does not have weakly dense periodic points in weak topology. Besides, it is obvious that $x=\{0\}\in  \mathbb{R}^n$ is periodic point in weak topology.

\end{proof}

\section{Sensitivity in weak topology}
 In this section, we investigate the sensitivity in weak topology in finite-dimensional Euclidean spaces.  We establish necessary and sufficient
conditions for strong and weak sensitivity in weak topology for each
of the five matrix classes. The proofs rely on explicit
choices of initial points and functionals, together
with direct computations of the corresponding
matrix iterates.

	\begin{Theorem}\label{ths1}
	Let $A$ be the real diagonal matrix defined in
\eqref{21}, and let $T(x)=Ax$ on $\mathbb R^n$. Then the following statements hold:

(i) If  $|\lambda_i|>1$ for each $i\in \{1,2,...,n\}$, then the linear operator  $T$ is strongly sensitive in weak topology.

(ii) If there is an $i\in \{1,2,...,n\}$ such that $|\lambda_i|\le1$, then the linear operator  $T$ is not strongly sensitive in weak topology.

(iii) If $\lambda_1=\lambda_2=...=\lambda_n$ and $|\lambda_1|\le1$, then the linear operator  $T$ is not weakly sensitive in weak topology.

(iv) If there are $i,j\in \{1,2,...,n\}$ such that $\lambda_i\neq \lambda_j$ or there is an $i\in \{1,2,...,n\}$ such that $|\lambda_i|>1$, then the linear operator  $T$ is weakly sensitive in weak topology.

  \end{Theorem}
\begin{proof}
(i) Take $\delta_a=1$. For any nonzero $x^{*}=(x_1^*,...,x_n^*)^T\in \mathbb{R}^{n*}\backslash\{0\}$, any $x=(x_1,...,x_n)^T\in\mathbb{R}^{n}$ and any $\varepsilon>0$,  Without loss of generality, assume that $x_{1}^{*}\neq 0$, then take $x_a=x+\frac{\varepsilon}{2x_{1}^{*}}e_1,y=x\in \mathbb{R}^n$, thus,
 we have 
$$p_{x^*}(x_a-x)=\left|\langle x_a-x,x^*\rangle\right|=\left|\frac{\varepsilon}{2x_{1}^{*}}x_{1}^{*}\right|=\frac{\varepsilon}{2}<\varepsilon,$$
and
$$p_{x^*}(y-x)=p_{x^*}(0)=0<\varepsilon.$$
Besides, for any $m\in\mathbb{N}$, we have
\begin{equation*}
\begin{aligned}
p_{x^*}(T^m(x)-T^m(y))&=|\langle(T^m(x)-T^m(y)),x^*\rangle| \\
&=|\langle A^m(x-y),x^*\rangle| \\
&=|\lambda_1^m\frac{\varepsilon}{2x_{1}^{*}}x_1^*| \\
&=|\lambda_1|^m\frac{\varepsilon}{2}.
\end{aligned}
\end{equation*}
Since  $|\lambda_1|>1$, for the $\varepsilon$ above, there exists $m\in\mathbb{N}$ large enough such that $|\lambda_1|^m\frac{\varepsilon}{2}>1=\delta_a$. Therefore, $T$ is strongly sensitive in weak topology.

(ii) Without loss of generality, assume that $|\lambda_1|\le1$. For any $\delta>0$, take $x_a^{*}=e_1 \in \mathbb{R}^{n*}\backslash\{0\}$, $x_b=e_1\in\mathbb{R}^{n}$ and $\varepsilon_a=\frac{\delta}{4}$. Then for any $x=(x_1,...,x_n)^T,y=(y_1,...,y_n)^T\in \mathbb{R}^n $ with $p_{x_a^*}(x-x_b)<\varepsilon_a$ and  $p_{x_a^*}(y-x_b)<\varepsilon_a$, we have 
$$p_{x_a^*}(x-x_b)=|x_1-1|<\varepsilon_a=\frac{\delta}{4} \text{ and } p_{x_a^*}(y-x_b)=|y_1-1|<\varepsilon_a=\frac{\delta}{4}.$$
Further, we have 
\begin{equation}\label{ths13}
|x_1-y_1|=|x_1-1-y_1+1|\le |x_1-1|+|y_1-1|<\frac{\delta}{2}.
\end{equation}
On the other hand, for any $m\in\mathbb{N}$, 
\begin{equation}\label{ths14}
\begin{aligned}
p_{x^*}(T^m(x)-T^m(y))&=|\langle(T^m(x)-T^m(y)),x^*\rangle| \\
&=|\langle A^m(x-y),x^*\rangle| \\
&=|\lambda_1^m(x_1-y_1)x_1^*+...+\lambda_n^m(x_n-y_n)x_n^*| \\
&=|\lambda_1|^m|x_1-y_1|\\
&\le|x_1-y_1|,
\end{aligned}
\end{equation}
where the last inequality follows since  $|\lambda_1|\le1$.
Combine (\ref{ths13}) and (\ref{ths14}), we have 
$$p_{x^*}(T^m(x)-T^m(y))<\delta,$$
which shows that $T$ is not strongly sensitive in weak topology.

(iii) For any $\delta>0$ and any $x^{*}=(x_1^*,...,x_n^*)^T\in \mathbb{R}^{n*}\backslash\{0\}$, take $x_c=(0,...,0)^T\in\mathbb{R}^{n}$ and $\varepsilon_b=\frac{\delta}{4}$. For any  $x=(x_1,...,x_n)^T,y=(y_1,...,y_n)^T\in \mathbb{R}^n $ with $p_{x^*}(x-x_c)<\varepsilon_b$ and  $p_{x^*}(y-x_c)<\varepsilon_b$, we have 
$$
p_{x^*}(x-x_c)<\varepsilon_b=\frac{\delta}{4} \text{ and }
p_{x^*}(y-x_c)<\varepsilon_b=\frac{\delta}{4}.$$
Further, we have 
\begin{equation}\label{ths23}
p_{x^*}(x-y)=p_{x^*}(x-x_c+x_c-y)\le p_{x^*}(x)+p_{x^*}(y)< \frac{\delta}{2}.
\end{equation}

On the other hand, for any $m\in\mathbb{N}$, since  $\lambda_1=\lambda_2=...=\lambda_n$, we have
\begin{equation}\label{ths24}
\begin{aligned}
p_{x^*}(T^m(x)-T^m(y))&=|\langle(T^m(x)-T^m(y)),x^*\rangle| \\
&=|\langle A^m(x-y),x^*\rangle| \\
&=|\lambda_1^m(x_1-y_1)x_1^*+...+\lambda_n^m(x_n-y_n)x_n^*| \\
&=|\lambda_1^m(x_1-y_1)x_1^*+...+\lambda_1^m(x_n-y_n)x_n^*| \\
&=|\lambda_1|^m|(x_1-y_1)x_1^*+...+(x_n-y_n)x_n^*|\\
&=|\lambda_1|^mp_{x^*}(x-y).
\end{aligned}
\end{equation}
By the assumption that $|\lambda_1|\le1$,  (\ref{ths23}) and (\ref{ths24}), we have 
$$p_{x^*}(T^m(x)-T^m(y))<\delta$$ 
for any $m\in\mathbb{N}$. Therefore, $T$ is not weakly sensitive in weak topology.

(iv)  Suppose that $\lambda_1=\lambda_2=...=\lambda_n$ and $|\lambda_1|>1$, then take $\delta_a=1$ and $x_b^{*}=e_1\in \mathbb{R}^{n*}\backslash\{0\}$. For any  $x=(x_1,...,x_n)^T\in \mathbb{R}^n $ and any $\varepsilon>0$, take $x_d=x+\frac{\varepsilon}{4}e_1,y_a=x\in \mathbb{R}^n$, then we have
 $$p_{x_b^*}(x_d-x)=\left|\langle\frac{\varepsilon}{4}e_1,e_1\rangle\right|=\left|\frac{\varepsilon}{4}\right|<\varepsilon,$$
$$p_{x_b^*}(y_a-x)=p_{x_b^*}(0)=0<\varepsilon.$$
Besides, for any $m\in\mathbb{N}$,
\begin{equation*}
\begin{aligned}
p_{x_b^{*}}(T^m(x)-T^m(y))&=\left|\langle(T^m(x)-T^m(y)),x_b^{*}\rangle\right| \\
&=\left|\langle A^m(x-y),x^*\rangle\right| \\
&=\left|\lambda_1^m\frac{\varepsilon}{4}\right| \\
&=\left|\lambda_1\right|^m\frac{\varepsilon}{4}.
\end{aligned}
\end{equation*}
Since  $|\lambda_1|>1$, for the $\varepsilon$ above, there exists $m\in\mathbb{N}$ large enough such that $|\lambda_1|^m\frac{\varepsilon}{4}>1=\delta_a$. Therefore, $T$ is weakly sensitive in weak topology.


Next, we will only consider that there exist $i,j\in\{1,2,...,n\}$ such that $\lambda_i\neq\lambda_j$. 
 Take $\delta_a=1$ and $x_c^{*}=e_i+e_j\in \mathbb{R}^{n*}\backslash\{0\}$. For any  $x=(x_1,...,x_n)^T\in \mathbb{R}^n $ and any $\varepsilon>0$, take $x_e=x+\frac{4}{\lambda_i-\lambda_j}e_i-\frac{4}{\lambda_i-\lambda_j}e_j,y_c=x\in \mathbb{R}^n$, then
\begin{equation*}
\begin{aligned}
p_{x^*}(x_e-x)&=\left|\langle x+\frac{4}{\lambda_i-\lambda_j}e_i-\frac{4}{\lambda_i-\lambda_j}e_j-x,x^*\rangle\right|\\
&=\left|\frac{4}{\lambda_i-\lambda_j}-\frac{4}{\lambda_i-\lambda_j}\right|\\
&=0<\varepsilon
\end{aligned}
\end{equation*}
and
$$p_{x^*}(y_a-x)=p_{x^*}(0)=0<\varepsilon.$$

Besides, take $m=1$, we have
\begin{equation*}
\begin{aligned}
p_{x^*}(T^m(x)-T^m(y))=&p_{x^*}(T(x)-T(y)) \\
=&\left|\langle(T(x)-T(y)),x^*\rangle\right| \\
=&\left|\langle A(x-y),x^*\rangle\right| \\
=&\left|\lambda_i(\frac{4}{\lambda_i-\lambda_j})+\lambda_j(-\frac{4}{\lambda_i-\lambda_j})\right| \\
=&4>1=\delta_0.
\end{aligned}
\end{equation*}
 Therefore, $T$ is weakly sensitive in weak topology.

\end{proof}

\begin{Theorem}\label{ths3}
	Let $A$ be the real Jordan matrix defined in
\eqref{22}, where at least one Jordan block
is nontrivial, and let $T(x)=Ax$ on $\mathbb R^n$. Then the following statements hold:
		

(i) If  $|\lambda_i|>1$ for each $i\in \{1,2,...,r\}$ , then the linear operator  $T$ is strongly sensitive in weak topology.

(ii) If there is an $i\in \{1,2,...,r\}$ such that $|\lambda_i|\le1$, then the linear operator  $T$ is not strongly sensitive in weak topology.

(iii) The linear operator  $T$ is weakly sensitive in weak topology for every choice
of the real eigenvalues
$\lambda_1,\ldots,\lambda_r$.

\end{Theorem}

\begin{proof}

(i)  Take $\delta_a=1$. For any $x^{*}=(x_1^*,...,x_n^*)^T\in \mathbb{R}^{n*}\backslash\{0\}$, any $x=(x_1,...,x_n)^T\in \mathbb{R}^n $ and any $\varepsilon>0$. If $x_{i}^{*}\neq 0$, then we take $x_a=x+\frac{\varepsilon}{2x_{i}^{*}}e_i,y=x\in \mathbb{R}^n$, thus,
 we have 
$$p_{x^*}(x-x_a)=\left|\langle x-x_a,x^*\rangle\right|=\left|\langle \frac{\varepsilon}{2x_{i}^{*}}e_i,x^*\rangle\right|=\frac{\varepsilon}{2}<\varepsilon,$$
and 
$$p_{x^*}(y-x)=p_{x^*}(0)=0<\varepsilon.$$
Besides, there exist $k\in\{1,2,...,r\}$ such that $m_1+m_2+...+m_{k-1}< i\le m_1+m_2+...+m_{k}$. Put $q_1=m_1+m_2+...+m_{k-1}$.
For any $l\in\mathbb{N}$, one has
\begin{equation*}
\begin{aligned}
p_{x^*}(T^l(x)-T^l(y))&=\left|\langle(T^l(x)-T^l(y)),x^*\rangle\right| \\
&=\left|\langle A^l(x-y),x^*\rangle\right| \\
&=\left|\langle\operatorname{diag}
(J_{m_1}(\lambda_1),\ldots,J_{m_r}(\lambda_r))\frac{\varepsilon}{2x_{i}^{*}}e_i,x^*\rangle\right| \\
&=\left|\sum_{t=1}^{i-q_1}C_l^{i-q_1-t}\lambda_k^{l-i+q_1+t}\frac{\varepsilon x_{q_1+t}^{*}}{2x_{i}^{*}}\right|.
\end{aligned}
\end{equation*}
Since  $|\lambda_k|>1$, for the $\varepsilon$ above, there exists $l\in\mathbb{N}$ large enough such that $$\left|\sum_{t=1}^{i-q_1}C_l^{i-q_1-t}\lambda_k^{l-i+q_1+t}\frac{\varepsilon x_{q_1+t}^{*}}{2x_{i}^{*}}\right|>1=\delta_a.$$ Therefore, $T$ is strongly sensitive in weak topology.

(ii)  Suppose that there exist an $i\in \{1,2,...,r\}$ such that $|\lambda_i|\le 1$ and that there is a $j\in\{1,2,...,r\}$ such that $m_j\ge2$. Then 
$$
J_{m_j}(\lambda_j)=\begin{pmatrix} \lambda_j & 1 & & &\\ & \lambda_j & 1 & & \\ & & \ddots & \ddots & & \\ & & & \lambda_j & 1\\ & & & & \lambda_j \end{pmatrix}_{m_j\times m_j}.
$$
Besides, there exist a $k\in\{1,2,...,r\}$ such that $m_1+m_2+...+m_{k-1}< i\le m_1+m_2+...+m_{k}$. Put $q=m_1+m_2+...+m_k$.
For any $\delta>0$, take $x_a^{*}=e_q \in \mathbb{R}^{n*}\backslash\{0\}$, $x_b=e_q\in\mathbb{R}^{n}$ and $\varepsilon_a=\frac{\delta}{4}$. Then for any $x=(x_1,...,x_n)^T,y=(y_1,...,y_n)^T\in \mathbb{R}^n $ with $p_{x_a^*}(x-x_b)<\varepsilon$ and  $p_{x_a^*}(y-x_b)<\varepsilon$, we have 
$$
p_{x^*}(x-x_b)=|x_q-1|<\varepsilon=\frac{\delta}{4} \text{ and }
p_{x^*}(y-x_b)=|y_q-1|<\varepsilon=\frac{\delta}{4}.$$
Further, we have 
\begin{equation}\label{ths13q}
|x_q-y_q|=|x_q-1-y_q+1|\le|x_q-1|+|y_q-1|<\frac{\delta}{2}.
\end{equation}
On the other hand, for any $l\in\mathbb{N}$, 
\begin{equation}\label{ths14q}
\begin{aligned}
p_{x^*}(T^l(x)-T^l(y))&=|\langle(T^l(x)-T^l(y)),x^*\rangle| \\
&=|\langle A^l(x-y),x^*\rangle| \\
&=|\lambda_i|^l|x_q-y_q|\\
&\le|x_q-y_q|,
\end{aligned}
\end{equation}
where the last inequality holds since  $|\lambda_i|\le1$.
Combine (\ref{ths13q}) and (\ref{ths14q}), we have 
$$p_{x^*}(T^l(x)-T^l(y))<\delta,$$
which shows that $T$ is not strongly sensitive in weak topology.

(iii) Since there is a $j\in\{1,2,...,r\}$ such that $m_j\ge2$. Then by (\ref{kci}), for any $k\in \mathbb{N}$, we have 
$$
J_{m_j}^k(\lambda_j)=\begin{pmatrix} \lambda_j^k & C_k^1\lambda_j^{k-1} & C_k^2\lambda_j^{k-2} & \ddots & C_k^{m_j-1}\lambda_j^{k-m_j+1}\\ &  \lambda_j^k & C_k^1\lambda_j^{k-1} & \ddots & C_k^{m_j-2}\lambda_j^{k-m_j+2} \\ & & \ddots & \ddots & & \\ & & & \lambda_j^k & C_k^1\lambda_j^{k-1}\\ & & & & \lambda_j^k \end{pmatrix}_{m_j\times m_j}.
$$
Put $t=m_1+m_2+...+m_j$.
Take $\delta_b=1$ and $x_b^{*}=e_{t-1} \in \mathbb{R}^{n*}\backslash\{0\}$. For any  $x=(x_1,...,x_n)^T\in \mathbb{R}^n $ and any $\varepsilon>0$, take $x_c=(x_1^c,,...,x_n^c)^T=x+2e_{t},
y_c=(y_1^c,...,y_n^c)^T=x$, then we have
 $$p_{x_b^*}(x_c-x)=0<\varepsilon \text{ and } p_{x_b^*}(y_c-x)=0<\varepsilon.$$
Besides,  if $\lambda_j\neq0$, then for any $k\in\mathbb{N}$,  one has 
\begin{equation}
\begin{aligned}
p_{x_b^{*}}(T^k(x)-T^k(y))&=|\langle(T^k(x)-T^k(y)),e_{t-1}\rangle| \\
&=|\langle A^k(x-y),e_{t-1}\rangle| \\
&=|\langle A^k(2e_{t}),e_{t-1}\rangle| \\
&=|2k\lambda^{k-1}_j|.
\end{aligned}
\end{equation}
Take $k=1$, then 
$$p_{x_b^{*}}(T^k(x)-T^k(y))=|2k\lambda^{k-1}_j|=2>1=\delta_b.$$
Therefore, $T$ is weakly sensitive in weak topology.

  If $\lambda_j=0$, then for $k=1$, again,
\begin{equation*}
\begin{aligned}
p_{x_b^{*}}(T(x)-T(y))&=|\langle(T(x)-T(y)),x_b^{*}\rangle| \\
&=|\langle A(x-y),x_b^{*}\rangle| \\
&=2>1=\delta_b.
\end{aligned}
\end{equation*}
Therefore, $T$ is  weakly sensitive in weak topology.

\end{proof}

\begin{Theorem}\label{ths5}
Let $A$ be the real block-diagonal matrix with nonreal eigenvalues
defined in \eqref{23}, and let $T(x)=Ax$
on $\mathbb R^n$. Then the linear operator  $T$ is strongly sensitive in weak topology for every choice
of the parameters
$r_j>0,
\theta_j\in(0,\tfrac12)\cup(\tfrac12,1)$, where $j=1,\ldots,\frac n2$.

\end{Theorem}
\begin{proof}

The characteristic polynomial of \(A\) is
\[
\chi_A(s)=
\prod_{i=1}^r
\big((s-a_i)^2+b_i^2\big),
\]
where $r=\frac{n}{2}$.
Since \(b_i\neq0\) for every \(i\in \{1,2,...,r\}\), we have
$\chi_A(s)>0$ for any $s\in\mathbb R$.
Consequently, both $A$ and \(A^T\) have no real eigenvalues. Let
$x^*=(x_1^*,\ldots,x_{n}^*)^T
\in\mathbb R^{n*}\setminus\{0\}$
be arbitrary, and write
$A^Tx^*=(y_1,\ldots,y_{n})^T$.
Since \(A^T\) has no real eigenvalues,
\(A^Tx^*\) cannot be a scalar multiple of \(x^*\).
Thus, there exist two distinct indices
\(i,j\in\{1,2,\ldots,n\}\) such that
$\Delta:=x_i^*y_j-x_j^*y_i\neq0$.

We now construct a vector
\(w=(w_1,w_2,\ldots,w_{n})^T\) satisfying
\[
\langle w,x^*\rangle=0
\text{ and }
\langle Aw,x^*\rangle=1.
\]
Since
$\langle Aw,x^*\rangle
=\langle w,A^Tx^*\rangle$,
it suffices to solve
$$
\displaystyle\sum_{k=1}^{n}x_k^*w_k=0 \text{ and }
\displaystyle\sum_{k=1}^{n}y_kw_k=1.
$$
To this end, let \(w_k=0\) for
\(k\notin\{i,j\}\). The above equations reduce to

$$x_i^*w_i+x_j^*w_j=0 \text{ and }
y_iw_i+y_jw_j=1.
$$
Since
\[
\begin{vmatrix}
x_i^*&x_j^*\\
y_i&y_j
\end{vmatrix}
=\Delta\neq0,
\]
the system has a unique solution given by
$w_i=-\frac{x_j^*}{\Delta}\text{ and }
w_j=\frac{x_i^*}{\Delta}$.
Hence, we have
$\langle w,x^*\rangle=0$
and
\[
\begin{aligned}
\langle Aw,x^*\rangle=\langle w,A^Tx^*\rangle=-\frac{x_j^*y_i}{\Delta}
+\frac{x_i^*y_j}{\Delta}=1.
\end{aligned}
\]

Now take \(\delta=1\). For any
\(x_0\in\mathbb R^{n}\) and \(\varepsilon>0\),
set
$x=x_0+2w \text{ and } y=x_0$.
Then 
$$p_{x^*}(x-x_0)
=2|\langle w,x^*\rangle|
=0<\varepsilon
\text{ and }
p_{x^*}(y-x_0)=0<\varepsilon.$$
On the other hand,
\[
\begin{aligned}
p_{x^*}(Tx-Ty)=p_{x^*}(Ax-Ay)=2|\langle Aw,x^*\rangle|=2>1=\delta.
\end{aligned}
\]
Therefore, the  operator $T$ is strongly sensitive in weak topology with
the sensitivity constant \(\delta=1\). In particular,
it is weakly sensitive in weak topology.

\end{proof}

\begin{Theorem}\label{sena}
Let $A$ be the real matrix defined in \eqref{24},
where at least one complex Jordan block is
nontrivial, and let $T(x)=Ax$ on $\mathbb R^n$.  Then the linear operator  $T$ is strongly sensitive in weak topology for every choice
of the parameters
$r_j>0,
\theta_j\in(0,\tfrac12)\cup(\tfrac12,1)$, where $j=1,\ldots,t$.

\end{Theorem}

\begin{proof}
The proof follows the same elementary
construction as in Theorem~\ref{ths5}.
For completeness, we specify the
characteristic polynomial and the resulting
coordinate construction for the present
complex Jordan matrix.

The characteristic polynomial of $A$ is
\[
\chi_A(s)=
\prod_{j=1}^{t}
\big((s-a_j)^2+b_j^2\big)^{m_j}.
\]
Since $b_j\neq0$ for every
$j\in\{1,\ldots,t\}$, we have
$\chi_A(s)>0$ for all $s\in\mathbb R$.
Therefore, $A$ has no real eigenvalues.
Since $A$ and $A^T$ have the same characteristic
polynomial, $A^T$ also has no real eigenvalues.

Let
$x^*=(x_1^*,x_2^*,\ldots,x_n^*)^T
\in\mathbb R^{n*}\setminus\{0\}$
be arbitrary, and write
$A^Tx^*=(y_1,y_2,\ldots,y_n)^T$.
Since $A^T$ has no real eigenvalues, there is no
$c\in\mathbb R$ such that
$A^Tx^*=cx^*$.
Consequently, $x^*$ and $A^Tx^*$ are linearly
independent. Hence, there exist
$i,j\in\{1,\ldots,n\}$, with $i\neq j$, such that
$\Delta:=x_i^*y_j-x_j^*y_i\neq0$.

Now, define
$w=-\frac{x_j^*}{\Delta}e_i
+\frac{x_i^*}{\Delta}e_j
\in\mathbb R^n$.
Then we have
$
\langle w,x^*\rangle
=-\frac{x_j^*x_i^*}{\Delta}
+\frac{x_i^*x_j^*}{\Delta}=0$.
Moreover,
\[
\begin{aligned}
\langle Aw,x^*\rangle=\langle w,A^Tx^*\rangle=-\frac{x_j^*y_i}{\Delta}
+\frac{x_i^*y_j}{\Delta}=\frac{x_i^*y_j-x_j^*y_i}{\Delta}=1.
\end{aligned}
\]

Next, take $\delta=1$. For any
$x_0\in\mathbb R^n$ and any $\varepsilon>0$,
choose
$x=x_0+2w$ and  $y=x_0$.
Then we have
$$p_{x^*}(x-x_0)=|\langle 2w,x^*\rangle|=0<\varepsilon \text{ and }
p_{x^*}(y-x_0)=|\langle 0,x^*\rangle|=0<\varepsilon.$$
On the other hand,
\[
\begin{aligned}
p_{x^*}(T(x)-T(y))=|\langle A(x-y),x^*\rangle|=2|\langle Aw,x^*\rangle|=2>1=\delta.
\end{aligned}
\]
Thus, for every nonzero $x^*\in\mathbb R^{n*}$,
every $x_0\in\mathbb R^n$, and every
$\varepsilon>0$, there exist $x,y\in\mathbb R^n$
satisfying the required conditions with the same
sensitivity constant $\delta=1$.

Therefore, $T$ is strongly sensitive in weak topology.

\end{proof}

\begin{Theorem}\label{th3qq2}
Let $A$ be the mixed real Jordan matrix defined
in \eqref{25}, and let $T(x)=Ax$ on $\mathbb R^n$. Then the following statements hold:


(i) The linear operator  $T$ is weakly sensitive in weak topology for every choice of  parameters
$\mu_1,\ldots,\mu_s$, $r_1,\ldots,r_t$ and
$\theta_1,\ldots,\theta_t$.

(ii) If $|\mu_i|>1$ for each $i\in\{1,2,...,s\}$,  then the linear operator  $T$ is strongly sensitive in weak topology.

(iii) If there is $i\in\{1,2,...,s\}$ such that $|\mu_i|\le 1$,  then the linear operator  $T$ is not strongly sensitive in weak topology.

\end{Theorem}

\begin{proof}
(i)  Put $q=q_1+q_2+...+q_s$ and  $\delta=1$.  Let  $x=(x_1,x_2,...,x_n)^T\in\mathbb{R}^{n}$ and  $\varepsilon>0$  be arbitrary.  And let
$$
B=\begin{pmatrix} \mathcal J_{m_1}(\lambda_1) & & \\ & \ddots & \\ & & \mathcal J_{m_t}(\lambda_t) \end{pmatrix}_{n-q\times n-q}.
$$
By Theorem \ref{ths5} and Theorem \ref{sena}, for any $r_i$ and $\theta_i$, where $i\in\{1,2,...,t\}$, $T|_B$ is strongly sensitive in weak topology. Therefore for $x_1^*=(1,0,...0)\in\mathbb R^{(n-q)*}\backslash\{0\}$, any $x_0\in\mathbb R^{n-q}$ and any
$\varepsilon>0$, there is $y_0\in\mathbb R^{n-q}$ such that $p_{x_1^*}(y_0-x_0)<\varepsilon$ and $p_{x_1^*}(Ay_0-Ax_0)>\delta$.

Now, take $x^*=e_{q+1}\in\mathbb R^{n*}\backslash\{0\}$, 
and take $x_a=(x_1,...,x_{q},y_0)^T\in\mathbb{R}^{n}$, where $y_0\in\mathbb R^{n-q}$ is selected as above.
Then we have 
$p_{x^*}(x-x_a)=p_{x_1^*}(y_0-x_0)<\varepsilon$ and $p_{x^*}(Ax-Ax_a)=p_{x_1^*}(Ay_0-Ax_0)>\delta$.
 Therefore, $T$ is weakly sensitive in weak topology.

(ii) Take $\delta=1$. For any $x^{*}=(x_1^*,...,x_n^*)^T\in \mathbb{R}^{n*}\backslash\{0\}$, any $x=(x_1,...,x_n)^T\in\mathbb{R}^{n}$ and any $\varepsilon>0$. Let $z_0^{*}=(x_1^*,...,x_q^*)^T\in\mathbb{R}^{q*}$, $z_1^{*}=(x_{q+1}^*,...,x_n^*)^T\in\mathbb{R}^{(n-q)*}$, $w_1=(x_1,...,x_q)^T\in\mathbb{R}^{q}$ and $w_2=(x_{q+1},...,x_n)^T\in\mathbb{R}^{n-q}$. 

Suppose that  $z_0^{*}=(x_1^*,...,x_q^*)^T\neq (0,...,0)^T$. Let
$$
C=\begin{pmatrix}J_{q_1}(\mu_1) & & \\ & \ddots & \\ & & J_{q_s}(\mu_s) \end{pmatrix}_{q\times q}.
$$
Since for any $i\in\{1,2,...,s\}$ we have $|\mu_i|>1$, by Theorem \ref{ths1} and Theorem \ref{ths3}, $T|_C$ is strongly sensitive in weak topology.  Therefore, for $z_0^{*}=(x_1^*,...,x_q^*)^T\in\mathbb{R}^{q*}$, there are $a,b\in\mathbb{R}^{q}$ such that $$p_{z_0^{*}}(a-w_1)<\varepsilon, p_{z_0^{*}}(b-w_1)<\varepsilon, p_{z_0^{*}}(T^m(a)-T^m(b))>\delta$$ for some $m\in\mathbb{N}$ large enough.
Therefore, we can choose $x_b=(a,x_{q+1},...x_n)^T\in\mathbb{R}^{n},y_b=(b,x_{q+1},...x_n)^T\in\mathbb{R}^{n}$. Hence, we have 
$$p_{x^*}(x-x_b)=p_{z_0^{*}}(a-w_1)<\varepsilon, p_{x^*}(x-y_b)=p_{z_0^{*}}(b-w_1)<\varepsilon,$$ 
and $$p_{x^*}(T^m(x_b)-T^m(y_b))=p_{z_0^{*}}(T^m(a)-T^m(b))>\delta.$$

 Therefore, $T$ is strongly sensitive in weak topology. 

Suppose that  $z_0^{*}=(x_1^*,...,x_n^*)^T=(0,...,0)^T$, then $z_1^{*}=(x_{q+1}^*,...,x_n^*)^T\neq(0,...,0)^T$. By Theorem \ref{ths5} and Theorem \ref{sena}, for any $r_i$ and $\theta_i$, where $i\in\{1,2,...,t\}$, $T|_B$ is strongly sensitive in weak topology. Therefore for $z_1^{*}$, any $x_0\in\mathbb R^{n-q}$ and any
$\varepsilon>0$, there is a $c\in\mathbb R^{n-q}$ such that $p_{z_1^{*}}(c-w_2)<\varepsilon$ and $p_{z_1^{*}}(Ac-Aw_2)>\delta$. Again, we can choose $x_C=(x_1,x_2,...,x_q,c)^T\in\mathbb{R}^{n},y_C=x=(x_1,x_2,...,x_n)^T\in\mathbb{R}^{n}$. Hence, we have 
$$p_{x^*}(x_C-x)=p_{z_1^{*}}(c-w_2)<\varepsilon,$$
and $$p_{x^*}(T^m(x_C)-T^m(y_C))=p_{z_1^{*}}(T^m(c)-T^m(w_2))>\delta.$$

 Therefore, $T$ is strongly sensitive in weak topology.

(iii) Let $\delta>0$ be arbitrary. And let $k\in\mathbb{N}$, $w=(w_1,w_2,...,w_n)^T,z=(z_1,z_2,...,z_n)^T\in \mathbb{R}^n $ be arbitrary. 
Since there is an $i\in\{1,2,...,s\}$ such that $|\mu_i|\le 1$, by Theorem \ref{ths1} and Theorem \ref{ths3}, $T|_C$ is not strongly sensitive in weak topology.  Therefore, for the $\delta>0$ above, there is a $x_d^{*}\in \mathbb{R}^{q*}\backslash\{0\}$, $x_d\in\mathbb{R}^{q}$ and $\varepsilon_d>0$ such that for any $k\in\mathbb{N}$ and any $x_e=(w_1,...,w_q)^T,y_e=(z_1,...,z_q)^T\in \mathbb{R}^q $ with $p_{x_d^{*}}(x_e-x_d)<\varepsilon_d$ and  $p_{x_d^{*}}(y_e-x_d)<\varepsilon_d$, we have $p_{x_d^{*}}(T|_C^k(x_e)-T|_C^k(y_e))\le\delta$.
Now, take $x_e^{*}=(x_d^{*},0,...,0)^T\in \mathbb{R}^{n*}\backslash\{0\}$, $w_a=(x_d,0,...,0)^T\in\mathbb{R}^{n}$. Then, for any $k\in\mathbb{N}$ and any $w=(w_1,w_2,...,w_n)^T,z=(z_1,z_2,...,z_n)^T\in \mathbb{R}^n $ with $p_{x_e^*}(w-w_a)<\varepsilon_d$ and  $p_{x_e^*}(z-w_a)<\varepsilon_d$, we have $$p_{x_e^*}(T^k(w)-T^k(z))=p_{x_d^*}(T|_C^k(x_e)-T|_C^k(y_e))\le\delta.$$ Therefore, $T$ is not strongly sensitive in weak topology.

\end{proof}

\section{Devaney chaos in weak topology}
  This section focuses on the investigation of Devaney chaos in weak topology in finite-dimensional Euclidean spaces. The preceding sections provide separate criteria for transitivity, density of periodic points, and sensitivity. We now combine these criteria according to the definitions in Section 2 to determine when the corresponding  strong and weak Devaney chaos in weak topology hold. The final results also address the Banks-type implications and the relationship between weak Devaney chaos and weak Li-Yorke chaos in weak topology.

\begin{Theorem}\label{dev1}

Let $A$ be the real diagonal matrix defined in
\eqref{21}, and let $T(x)=Ax$ on $\mathbb R^n$.
Then linear operator  $T$ is never strongly Devaney chaotic in the weak topology.
Moreover, $T$ is weakly Devaney chaotic in the weak topology
if and only if both of the following conditions hold:
\begin{enumerate}
\item the diagonal entries are not all equal; that is, there
exist $i,j\in\{1,\ldots,n\}$ such that $\lambda_i\ne\lambda_j$;
\item at least one diagonal entry has modulus one; that is,
there exists $k\in\{1,\ldots,n\}$ such that
$|\lambda_k|=1$.
\end{enumerate}

\end{Theorem}

\begin{proof}
By Theorem~\ref{th2}, $T$ is weakly transitive in weak topology if and only if
the diagonal entries are not all equal, and it is never
strongly transitive in weak topology. By Theorem~\ref{th5}, $T$ has weakly
dense periodic points in weak topology if and only if $|\lambda_k|=1$ for
at least one index $k$. The same theorem also shows that
strong density of periodic points in weak topology cannot hold unless
$|\lambda_i|=1$ for every $i$.

It remains to consider sensitivity in weak topology. Theorem~\ref{ths1}
states that $T$ is not weakly sensitive in weak topology only when all
diagonal entries are equal and their common modulus is
at most one; in every other case, $T$ is weakly sensitive in weak topology.
In particular, whenever the transitivity in weak topology condition in
Theorem~\ref{th2} holds, weak sensitivity in weak topology follows
automatically. Hence the three conditions defining weak
Devaney chaos in weak topology are equivalent to the two conditions stated
in the theorem.

Finally, strong Devaney chaos in weak topology is impossible because
Theorem~\ref{th2} rules out strong transitivity in weak topology for every
real diagonal matrix.

\end{proof}

A straightforward consequence of the previous result is the following corollary.
\begin{Corollary}
Consider the dynamical system $Tx=Ax$, where $x\in\mathbb{R}$ and $A$ is a $1\times 1$  matrix.
Then the linear operator $T$ is not weakly Devaney chaotic in weak topology.

\end{Corollary}

\begin{Theorem}
Let $A$ be the real Jordan matrix defined in
\eqref{22}, where at least one Jordan block
is nontrivial, and let $T(x)=Ax$ on $\mathbb R^n$. Then:
\begin{enumerate}
\item  the linear operator  $T$ is never strongly Devaney chaotic in the weak topology;
\item  the linear operator  $T$ is weakly Devaney chaotic in the weak topology if
and only if there exists $j\in\{1,\ldots,r\}$ such that
$|\lambda_j|=1$.
\end{enumerate}

\end{Theorem}

\begin{proof}
Theorem~\ref{th3} shows that $T$ is weakly transitive but
not strongly transitive in weak topology. By Theorem~\ref{th6}, $T$ has
weakly dense periodic points in weak topology if and only if at least one
eigenvalue $\lambda_j$ satisfies $|\lambda_j|=1$; moreover,
$T$ never has strongly dense periodic points in weak topology in this
nontrivial Jordan-block case. Finally, Theorem~\ref{ths3}
shows that $T$ is weakly sensitive in weak topology for every choice of
$\lambda_1,\ldots,\lambda_r$.

Consequently, weak Devaney chaos in weak topology holds precisely when
there is an eigenvalue of modulus one. Strong Devaney
chaos in weak topology cannot hold because strong transitivity fails by
Theorem~\ref{th3}.

\end{proof}

\begin{Theorem}
	Let $A$ be the real block-diagonal matrix with nonreal eigenvalues
defined in \eqref{23}, and let $T(x)=Ax$
on $\mathbb R^n$.
Then:
\begin{enumerate}
\item the linear operator  $T$ is strongly Devaney chaotic in the weak topology
if and only if
$r_j=1\text{ and } \theta_j \text{  is a rational number for every }j=1,\ldots,\frac n2$;
\item $T$ is weakly Devaney chaotic in the weak topology
if and only if there exists $j\in\{1,\ldots,\frac n2\}$ such that
$r_j=1\text{ and } \theta_j\text{  is a rational number }$.
\end{enumerate}
\end{Theorem}

\begin{proof}
By Theorem~\ref{th4}, $T$ is strongly transitive in weak topology. In
particular, it is also weakly transitive in weak topology. Theorem~\ref{ths5}
shows that $T$ is strongly sensitive in weak topology, and hence weakly
sensitive in weak topology.

It remains to determine the density of periodic points in weak topology.
By Theorem~\ref{th61q}, the periodic points are strongly
dense in weak topology if and only if every block satisfies
$r_j=1$ and $\theta_j\in\mathbb Q$. The same theorem
shows that periodic points are weakly dense in weak topology if and only
if at least one block satisfies these two conditions.
Combining these conclusions with transitivity and
sensitivity in weak topology proves both assertions.

\end{proof}

\begin{Theorem}\label{th3qz}
Let $A$ be the real matrix defined in \eqref{24},
where at least one complex Jordan block is
nontrivial, and let $T(x)=Ax$ on $\mathbb R^n$. Then:

\begin{enumerate}
\item the linear operator  $T$ is not strongly Devaney chaotic in the weak topology;
\item  the linear operator  $T$ is weakly Devaney chaotic in the weak topology
if and only if there exists $i\in\{1,\ldots,t\}$ such that
$r_i=1\text{ and } \theta_i\text{  is a rational number }$.
\end{enumerate}
\end{Theorem}

\begin{proof}
Theorem~\ref{th3q} shows that $T$ is strongly transitive in weak topology.
Theorem~\ref{sena} shows that $T$ is strongly sensitive in weak topology.
However, by Theorem~\ref{th7}, $T$ does not have strongly
dense periodic points in weak topology. Hence $T$ cannot be strongly
Devaney chaotic in weak topology.

Theorem~\ref{th7} also states that the periodic points
are weakly dense in weak topology if and only if at least one block
satisfies $r_j=1$ and $\theta_j\in\mathbb Q$.
Since strong transitivity in weak topology implies weak transitivity in weak topology and
strong sensitivity in weak topology implies weak sensitivity in weak topology, all three
conditions for weak Devaney chaos in weak topology hold exactly under
this periodic-point condition.

\end{proof}

\begin{Theorem}\label{th3qz1}
Let $A$ be the mixed real Jordan matrix defined
in \eqref{25}, and let $T(x)=Ax$ on $\mathbb R^n$.
Then:
\begin{enumerate}
\item the linear operator  $T$ is not strongly Devaney chaotic in the weak topology;
\item the linear operator  $T$ is weakly Devaney chaotic in the weak topology
if and only if at least one of the following conditions holds:
\begin{enumerate}
\item there exists $i\in\{1,\ldots,s\}$ such that
$|\mu_i|=1$;
\item there exists $i\in\{1,\ldots,t\}$ such that
$r_i=1$ and $\theta_i$ is a rational number.
\end{enumerate}
\end{enumerate}
\end{Theorem}

\begin{proof}
By Theorem~\ref{th3qq}, $T$ is weakly transitive but not
strongly transitive in weak topology. By Theorem~\ref{th3qq2}, $T$ is
weakly sensitive in weak topology. Therefore, weak Devaney chaos in weak topology is
equivalent in this class to the existence of weakly dense
periodic points in weak topology.

Theorem~\ref{th3qq1} states that the periodic points are
weakly dense in weak topology precisely when at least one real eigenvalue
has modulus one, or at least one nonreal block has
$r_j=1$ and rational rotation parameter $\theta_j$.
This gives the asserted criterion. Since strong
transitivity in weak topology fails by Theorem~\ref{th3qq}, strong
Devaney chaos in weak topology is impossible.
\end{proof}

In classical topological dynamical systems with the standard norm topology, the famous Banks' theorem (transitivity and density of periodic points imply  sensitivity) is not only simplifying the definition of Devaney chaos but also showing us the relationship between
transitivity, periodic points and sensitivity. The following theorem considers the Banks et al. theorem in finite-dimensional space with weak topology.
\begin{Theorem}
For all the finite-dimensional real linear systems
considered in this paper, the following statements hold:

\begin{enumerate}
\item If the linear operator  $T$ is strongly transitive in weak topology,
then it is strongly sensitive in weak topology.

\item If the linear operator  $T$ is weakly transitive in weak topology,
then it is weakly sensitive in weak topology.
\end{enumerate}

Consequently, in weak topology, both the strong and weak versions of
Banks' theorem hold for the matrix classes considered
in this paper.
\end{Theorem}

\begin{proof}
For each of the five matrix classes, the
strong transitivity criteria established in
Section 3 imply the corresponding strong
sensitivity criteria in Section 5.

Similarly, the weak transitivity criteria
established in Section 3 imply the corresponding
weak sensitivity criteria in Section 5.

Therefore, both implications hold for all
five classes of matrices considered in this paper.

\end{proof}

It is well known that, in classical topological dynamical system, Devaney chaos implies  Li-Yorke chaos \cite{q79}. However, the following theorem shows that the result does not hold in any $n$-dimensional space with weak topology, where $n\ge 2$.
\begin{Theorem}
For any $n\ge 2$, there exists a  linear dynamical system $T:\mathbb{R}^n\to \mathbb{R}^n$ $T$ is weakly Devaney chaotic in weak topology but not weakly Li–Yorke chaotic in weak topology.

\end{Theorem}

\begin{proof}
Let 
$$A=\operatorname{diag}
(1,2,0,\ldots,0).$$ Then by Theorem \ref{dev1}, the linear operator  $T$  is  weakly Devaney chaotic in weak topology. On the other hand, by \cite[Theorem 5]{q83}, $T$ not weakly Li–Yorke chaotic in weak topology.

\end{proof}

Conversely, we can also construct a counterexample to show that weak Li-Yorke chaos does not imply weak Devaney chaos in weak topology.

\begin{Theorem}
For any $n\ge 2$, there exists a  linear dynamical system $T:\mathbb{R}^n\to \mathbb{R}^n$ such that $T$ is  weakly Li–Yorke chaotic in weak topology but not weakly Devaney chaotic in weak topology.

\end{Theorem}

\begin{proof}
Let 
$$A=\operatorname{diag}
(-2,2,0,\ldots,0).$$
 Then by \cite[Theorem 5]{q83}, $T$ is weakly Li–Yorke chaotic in weak topology.  On the other hand, 
by Theorem \ref{dev1}, $T$ is not weakly Devaney chaotic in weak topology.
\end{proof}

\section*{Acknowledgements}
This work is supported by the National Natural Science Foundation of China (Grant No. 12471160).


\begin{thebibliography}{0}


\bibitem{q86}
A. Aviles,
The unit ball of the Hilbert space in its weak topology,
Proc. Amer. Math. Soc. 135 (2007), no. 3, 833--836.

\bibitem{q09}
J. Banks, J. Brooks, G. Cairns, G. Davis, and P. Stacey,
On Devaney's definition of chaos,
Amer. Math. Monthly 99 (1992), 332--334.

\bibitem{q84}
F. Bayart and E. Matheron,
Dynamics of Linear Operators,
Cambridge Tracts in Mathematics, vol. 179,
Cambridge University Press, Cambridge, 2009.

\bibitem{q89}
N. C. Bernardes Jr., A. Bonilla, V. Müller, et al.,
Distributional chaos for linear operators,
J. Funct. Anal. 265 (2013), no. 9, 2143--2163.

\bibitem{q99}
N. C. Bernardes Jr., et al.,
Li--Yorke chaos in linear dynamics,
Ergodic Theory Dynam. Systems (2015), 1--23.

\bibitem{q92}
G. Birkhoff,
Dynamical Systems,
Amer. Math. Soc., Washington, DC, 2008.

\bibitem{q95}
G. Chen, S. B. Hsu, and J. Zhou,
Chaotic vibrations of the one-dimensional wave equation due to a self-excitation boundary condition.
Part I: Controlled hysteresis,
Trans. Amer. Math. Soc. 350 (1998), 4265--4311.

\bibitem{q87}
J. B. Conway,
A Course in Functional Analysis,
Springer-Verlag, Berlin, 1990.

\bibitem{a3}
R. Devaney,
An Introduction to Chaotic Dynamical Systems,
Benjamin/Cummings Publishing Co., Menlo Park, CA, 1986.

\bibitem{q98}
G. Godefroy and J. H. Shapiro,
Operators with dense, invariant, cyclic vector manifolds,
J. Funct. Anal. 98 (1991), 229--269.

\bibitem{q88}
K.-G. Grosse-Erdmann and A. Peris,
Linear Chaos,
Universitext, Springer, London, 2011.

\bibitem{q93}
M. W. Hirsch, S. Smale, and R. L. Devaney,
Differential Equations, Dynamical Systems, and an Introduction to Chaos,
3rd ed., Academic Press, New York, 2013.

\bibitem{q79}
W. Huang and X. Ye,
Devaney's chaos or 2-scattering implies Li--Yorke's chaos,
Topology Appl. 117 (2002), no. 3, 259--272.

\bibitem{a1}
T. Li and J. A. Yorke,
Period three implies chaos,
Amer. Math. Monthly 82 (1975), 985--992.

\bibitem{q91}
J. Li and X. Ye,
Recent development of chaos theory in topological dynamics,
Acta Math. Sin. (Engl. Ser.) 32 (2016), no. 1, 83--114.

\bibitem{q96}
Y. G. Li,
Chaos in Partial Differential Equations,
International Press, Somerville, MA, 2004.

\bibitem{q81}
D. Margalit, J. Rabinoff, and L. Rolen,
Interactive Linear Algebra,
Georgia Institute of Technology Press, Atlanta, GA, 2017.

\bibitem{q9}
D. Ruelle and F. Takens,
On the nature of turbulence,
Commun. Math. Phys. 20 (1971), 167--192.

\bibitem{q85}
S. Shkarin,
Non-sequential weak supercyclicity and hypercyclicity,
J. Funct. Anal. 242 (2007), 37--77.

\bibitem{q94}
S. Wiggins,
Introduction to Applied Nonlinear Dynamical Systems and Chaos,
2nd ed., Springer, New York, 2003.

\bibitem{q78}
Q. Yang and P. Zhu,
Li--Yorke chaos in linear systems with weak topology on Hilbert spaces,
Int. J. Bifurcation Chaos 34 (2024), no. 10, 2450122.

\bibitem{q77}
Q. Yang and P. Zhu,
Li--Yorke chaos of wave equations with linear boundary conditions under the weak topology,
J. Math. Anal. Appl. 552 (2025), no. 2, 129789.

\bibitem{q76}
X. Zhang, N. Jiang, Q. Yang, and G. Chen,
Li--Yorke chaos of linear differential equations in a finite-dimensional space with a weak topology,
Chaos 33 (2023), no. 8, 081104.

\bibitem{q83}
X. Zhang and G. Chen,
Linear Li--Yorke chaos in a finite-dimensional space with weak topology,
Int. J. Bifurcation Chaos 31 (2021), no. 14, 2150219.

\bibitem{q82}
P. Zhu and Q. Yang,
Li--Yorke chaos in weak topology of the $n$-dimensional linear systems,
J. Math. Anal. Appl. 529 (2024), no. 1, 127574.

\bibitem{q97}
P. X. Zhu and Q. G. Yang,
Chaos of the 2D linear hyperbolic equation with general van der Pol type boundary condition,
J. Math. Phys. 63 (2022), 072702.






\end{thebibliography}

\end{document}